\documentclass[11pt,a4paper]{article}
\usepackage[T1]{fontenc}\usepackage[utf8]{inputenc}\usepackage{lmodern}
\usepackage[english]{babel}
\usepackage{amsmath,amssymb,amsthm}
\usepackage[margin=25mm]{geometry}
\usepackage{longtable,array,enumitem,booktabs}
\usepackage[hidelinks,unicode]{hyperref}
\hypersetup{pdftitle={Harmonic functions on complex analytic germs with an isolated singularity},pdfauthor={Flavio Mosca},pdfkeywords={harmonic functions, isolated singularities, complex analytic germs, Picard principle, Green function, multiplicity, Milnor fibers, Ak surfaces}}
\newcolumntype{L}[1]{>{\raggedright\arraybackslash}p{#1}}
\setlist{itemsep=2pt,topsep=3pt}
\newcommand{\R}{\mathbb R}\newcommand{\C}{\mathbb C}
\newcommand{\dd}{\mathrm d}
\newcommand{\osc}{\operatorname{osc}}\newcommand{\Capp}{\operatorname{Cap}}

\newtheoremstyle{n}{6pt}{6pt}{\itshape}{}{\bfseries}{.}{0.5em}{\thmname{#1}\thmnumber{ #2}\thmnote{ (#3)}}
\theoremstyle{n}
\newtheorem{teo}{Theorem}[section]\newtheorem{prop}[teo]{Proposition}\newtheorem{lem}[teo]{Lemma}\newtheorem{cor}[teo]{Corollary}
\newtheoremstyle{nr}{6pt}{6pt}{}{}{\bfseries}{.}{0.5em}{\thmname{#1}\thmnumber{ #2}\thmnote{ (#3)}}
\theoremstyle{nr}
\newtheorem{defi}[teo]{Definition}\newtheorem{oss}[teo]{Remark}
\newcommand{\tema}[1]{\par\medskip\noindent{\itshape #1.}\enspace}
\newtheorem{teoI}{Theorem}
\title{Harmonic functions on complex analytic germs\\with an isolated singularity}
\author{Flavio Mosca}\date{24 December 2026}
\begin{document}
\maketitle
\begin{abstract}
Let $X\subset\C^N$ be a reduced complex analytic germ of pure dimension $n\ge2$, with an isolated singularity at $0$, connected regular part near $0$, and the metric induced by the ambient space. We prove that every bounded harmonic function near $0$ has a limit at $0$, with a logarithmic remainder estimate. The positive harmonic functions vanishing on an outer link are positive multiples of a single function, whose normalization to flux $1$ is asymptotic to $\rho^{2-2n}/((2n-2)\sigma_{2n-1}\operatorname{mult}_0X)$. Every positive harmonic function near $0$ is a multiple of this generator plus a bounded function. The tangent cone may be reducible or have components of multiplicity greater than one. The passage to positive functions uses a description of limit values at the vertex by flux measures for subanalytic germs with an isolated singularity and connected link, analytic away from the vertex; for these germs the existence of the limit is thus equivalent to the Picard principle. For the surfaces $xy=az^{\mathsf k+1}$, $\mathsf k\ge2$, we determine the optimal exponent $2/(\mathsf k-1)$ in the logarithmic estimate, the asymptotic coefficient, and the explicit remainder profile; the Harnack condition on the links fails. For families of smooth Riemannian manifolds with boundary identified with a link, converging to the germ away from the vertex (e.g., families of Milnor fibers or resolutions), with no assumption on the geometry of the collapsing part, Green functions whose poles tend to the vertex converge to the generator, regardless of the choice of the poles. Finally, in every real dimension $d\ge3$ we exhibit Whitney regular semialgebraic germs with link diffeomorphic to a sphere, on which a bounded harmonic function has no limit and the Picard principle fails.
\end{abstract}

\noindent\textbf{Mathematics Subject Classification (2020).} Primary 31C12; Secondary 31C35, 32S05, 32S25, 32S55, 35J05, 58J05, 32B20, 14P10.

\noindent\textbf{Keywords.} Harmonic functions, isolated singularities, complex analytic germs, Picard principle, Green function, multiplicity, Milnor fibers, $A_{\mathsf k}$ surfaces.

{\small\tableofcontents}

\section{Introduction}\label{sec:intro}
Let $X$ be an analytic germ at $0$ in a Euclidean space, regular away from $0$, and consider on its regular part $X^*$ the induced Riemannian metric. Two natural questions on the behavior of harmonic functions near $0$ are the following: does a bounded harmonic function have a limit at the singular point? How many positive harmonic functions vanishing on an outer link are there, up to multiples? In \cite{M2} both questions were answered under a uniform Harnack condition on the links along a sequence of radii. In \cite{M3} we constructed a real semialgebraic germ of dimension $3$, with link diffeomorphic to $S^2$, on which a bounded harmonic function has no limit. For complex germs the question was open already for the surfaces $A_{\mathsf k}=\{xy=az^{\mathsf k+1}\}$ with $\mathsf k\ge2$ (question (Q5) in \cite{M3}): their link consists of two lobes joined by a junction that becomes thinner as the radius tends to zero, and the Harnack condition of \cite{M2} fails (Section~\ref{sec:es}).

In this paper we prove, for complex germs with connected regular part, the existence of the limit for bounded harmonic functions and the uniqueness, up to positive multiples, of positive harmonic functions vanishing on an outer link, with no condition on the tangent cone. If the tangent cone of $X$ at $0$ is reduced and irreducible, the vertex is an indecomposable point in the sense of \cite[Definition~1.1 and Lemma~1.2]{Guo}; since the vertex has zero capacity, bounded harmonic functions are weakly harmonic across $0$, and the Harnack inequality \cite[Theorem~1.7(ii)]{Guo} already yields the existence of the limit, with a H\"older modulus of continuity. Theorem~\ref{I:A} does not require this assumption: for $A_{\mathsf k}$, $\mathsf k\ge2$, the tangent cone is the pair of planes $\{xy=0\}$, the vertex is not indecomposable and the remainder is not a power of $\rho$ (Theorem~\ref{I:C}).

\paragraph{Notation and setting.} For a germ $X\subset\C^N$ of pure dimension $n$ we consider on $X^*$ the Riemannian metric induced by $\C^N$, the Riemannian measure $\tau$ and the Laplacian $\Delta$. We set
\[
\rho=|x|,\qquad\Omega_r=X\cap\{0<\rho<r\},\qquad L_r=X\cap\{\rho=r\},
\]
and $\sigma_{2n-1}$ denotes the volume of the unit sphere of $\R^{2n}$. We write $\operatorname{mult}_0X$ for the multiplicity of $X$ at $0$, that is, the degree of its tangent cone. For a regular domain $D$, $G_D(\cdot,y)$ denotes the Green function of $D$ with pole $y$, vanishing on $\partial D$ (Section~\ref{sec:prel}); $G(\cdot,y)$ and $G_R$ denote the Green functions of $\Omega_R$ with poles at $y$ and at the vertex, respectively.

The model examples are the surfaces
\[
A_{\mathsf k}=\{(x,y,z)\in\C^3:\ xy=az^{\mathsf k+1}\},\qquad a\ne0,\ \mathsf k\ge1\ \text{an integer}.
\]
They are normal germs of multiplicity $2$, with an isolated singularity and connected regular part. For $\mathsf k=1$ one obtains the quadric cone; for $\mathsf k\ge2$ the tangent cone is the pair of planes $\{xy=0\}$, and the link consists of two lobes joined by a junction that becomes thinner as the radius tends to zero.

\begin{teoI}[Limit at the vertex; Theorem~\ref{teo:A}]\label{I:A}
Let $X\subset\C^N$ be a reduced complex analytic germ at $0$, of pure dimension $n\ge2$, with an isolated singularity and $X^*$ connected near $0$. Every bounded harmonic function $u$ on a punctured neighborhood of $0$ in $X$ has a limit $u(0)$ at $0$, and
\[
|u-u(0)|\le C\,\bigl(\log(1/\rho)\bigr)^{-\alpha}\sup|u|
\]
near $0$, with $\alpha>0$ depending only on the germ and $C$ depending on the germ and on the neighborhood.
\end{teoI}

\begin{teoI}[Green profile; Theorem~\ref{teo:prof}, Proposition~\ref{prop:dec}, Corollary~\ref{cor:posit}]\label{I:B}
Under the same assumptions, for $R$ small the positive harmonic functions on $\Omega_R$, continuous up to $L_R$ and vanishing on $L_R$, are the positive multiples of a single function $G_R$. If $G_R$ has flux $1$, that is, $\int_{L_R}\partial_\nu G_R\,\dd S=1$ with $\nu$ the normal pointing toward $0$, then
\[
\rho^{2n-2}\,G_R\longrightarrow\frac1{(2n-2)\,\sigma_{2n-1}\operatorname{mult}_0X}
\]
uniformly as $\rho\to0$. If $u$ is positive harmonic on $\Omega_{R'}$ and $0<R<R'$, with $R$ small, then $u=qG_R+u_{\rm b}$ on $\Omega_R$, with a unique $q\ge0$ and $u_{\rm b}$ bounded harmonic with a limit at $0$.
\end{teoI}

\noindent Theorem~\ref{I:A} is Theorem~\ref{teo:A}; if $X^*$ has several components, the limit exists on each branch (Corollary~\ref{cor:rami}) and Theorem~\ref{I:B} applies to each branch, with its own multiplicity. In Theorem~\ref{I:B}, the uniqueness of $G_R$ and the profile are Theorem~\ref{teo:prof}, the decomposition $u=qG_R+u_{\rm b}$ is Proposition~\ref{prop:dec}, and the formula for $q$ is Corollary~\ref{cor:posit}.

The logarithmic estimate of Theorem~\ref{I:A} cannot in general be replaced by a power of $\rho$, and the exponent $\alpha$ depends on the germ.

\begin{teoI}[The surfaces $A_{\mathsf k}$; Theorems~\ref{teo:opt} and~\ref{teo:coeff}]\label{I:C}
Let $X=A_{\mathsf k}=\{xy=az^{\mathsf k+1}\}\subset\C^3$, $a\ne0$, with $\mathsf k\ge2$ an integer, and $\beta=2/(\mathsf k-1)$. For every bounded harmonic function $u$ near $0$ there is $\mathsf c(u)\in\R$ such that
\[
u=u(0)+\mathsf c(u)\,\operatorname{sgn}\bigl(\log|x/y|\bigr)\,\min\Bigl\{1,\frac{|\log|x/y||}{(\mathsf k-1)\log(1/\rho)}\Bigr\}\bigl(\log(1/\rho)\bigr)^{-\beta}+o\bigl((\log(1/\rho))^{-\beta}\bigr)
\]
uniformly as $\rho\to0$, and $\mathsf c(u)\ne0$ for some $u$. The product of the sign and the minimum is understood to be $1$ where $y=z=0$, $-1$ where $x=z=0$ and $0$ where $|x|=|y|$.
\end{teoI}

\noindent The asymptotic formula with the coefficient $\mathsf c(u)$ is Theorem~\ref{teo:coeff}; the existence of functions with $\mathsf c(u)\ne0$ and the optimality of the exponent $\beta$ are Theorem~\ref{teo:opt}. Since $2/(\mathsf k-1)\to0$ as $\mathsf k\to\infty$, there is no exponent $\alpha>0$ for which Theorem~\ref{I:A} holds on all germs, not even among normal surfaces of multiplicity $2$.

\paragraph{Outline of the proof.} The regular part of a complex germ is a minimal submanifold of the ambient space, and $\tau(\Omega_r)=O(r^{2n})$. This gives, for every bounded harmonic function $u$ on $\Omega_R$, the weighted energy estimate $\int_{\Omega_{R/2}}\rho^{2-2n}|\nabla u|^2<\infty$ (Proposition~\ref{prop:en}). For the existence of the limit it then suffices to estimate the Poincar\'e constants of the annuli $\{\rho\simeq r\}$, with the energy computed on wider annuli: if they are at most $\Lambda(r)\,r^2$, it is enough that $\sum_j\Lambda(2^{-j})^{-1}$ diverges (Theorem~\ref{teo:crit}). For complex germs one obtains $\Lambda(r)=C\log(1/r)$, up to a negligible additive error (Proposition~\ref{prop:cor}), and the harmonic series diverges. The logarithmic estimate is obtained by slicing $X$ with the one-dimensional fibers of linear projections. For generic parameters these fibers are connected, by a monodromy argument (Lemma~\ref{lem:conn}), and their Poincar\'e constant is controlled by the minimal distance between the branch values (Proposition~\ref{prop:riv}). The logarithmic factor corresponds to the resistance of a conformal cylinder of fixed circumference and length of order $\log(1/r)$, and for $A_{\mathsf k}$, $\mathsf k\ge2$, it is of the right order (Remark~\ref{oss:poinc}). In the real germs of Section~\ref{sec:es}, by contrast, the conductance of the neck is a power of $r$; a direct construction yields a bounded harmonic function with different limits on the two lobes.

The passage from Theorem~\ref{I:A} to Theorem~\ref{I:B} goes through the Green functions of $\Omega_R$ vanishing on $L_R$. By the Poisson formula, the value at $y$ of a bounded harmonic function with continuous datum $b$ on the outer link is the integral of $b$ with respect to the flux measure of the Green function with pole at $y$. As the pole tends to the vertex, these functions converge, along subsequences, to positive harmonic functions vanishing on $L_R$ and of flux $1$. The limit values of $h_b$ at $0$ are then exactly the integrals of $b$ with respect to the flux measures of such functions (Theorem~\ref{teo:cl}); this is the form, for germs, of the description of limit values given by Nakai on ends \cite{Nakai} (Remark~\ref{oss:nakai}). This description does not use the complex structure and holds for the subanalytic germs with an isolated singularity and connected link considered in \cite{M2}. If every bounded harmonic function has a limit, as Theorem~\ref{I:A} guarantees, the flux measures coincide. Since a harmonic function vanishing on $L_R$ is determined by its normal derivative, the positive functions vanishing on $L_R$ are the positive multiples of a single function. The coefficient of the profile is obtained by comparing the generator with $\rho^{2-2n}$: this function is superharmonic, and its flux through the inner links tends to a multiple of the density of $X$ at $0$, that is, of the multiplicity. The difference between the two functions is the potential of a measure of finite mass; this potential is negligible in mean on the annuli and does not affect the behavior at the vertex.

\paragraph{Smoothings and resolutions.} Section~\ref{sec:smooth} deals with families of smooth manifolds converging to a germ away from the vertex, with no assumption on the geometry near the vertex. Milnor fibers and resolutions with metrics $\pi^*g_0+\varepsilon^2\tilde g$ are examples. The oscillation of harmonic functions near the collapsing part converges to the oscillation on the germ (Theorem~\ref{teo:stab}). The Green functions whose poles tend to the vertex converge to $G_R$, whatever the choice of the poles, and in the iterated limit they have the profile of Theorem~\ref{I:B} (Theorem~\ref{teo:gconv}, Corollary~\ref{cor:D}); the independence of the poles relies on the Picard principle.

\paragraph{Organization.} Section~\ref{sec:prel} collects preliminaries. Sections~\ref{sec:crit}--\ref{sec:lim} contain the proof of Theorem~\ref{I:A}, Sections~\ref{sec:pos} and~\ref{sec:prof} that of Theorem~\ref{I:B}. Section~\ref{sec:smooth} deals with desingularizing families, Section~\ref{sec:es} with the surfaces $A_{\mathsf k}$ and with real germs.

\section{Preliminaries}\label{sec:prel}
\subsection*{Germs and notation}\addcontentsline{toc}{subsection}{Germs and notation}
\tema{Complex analytic germ}Unless otherwise specified (in particular in Sections~\ref{sec:pos}, \ref{sec:smooth} and~\ref{sec:es}), $X\subset\C^N$ is a reduced complex analytic germ at $0$, of pure dimension $n\ge2$, regular away from $0$, and $X^*=X\setminus\{0\}$ is connected near $0$. We keep the notation of the introduction, which is recalled here together with the rest. We do not assume $X$ to be normal. The real dimension is $d=2n$.

\tema{The surfaces $A_{\mathsf k}$}The surfaces $A_{\mathsf k}=\{xy=az^{\mathsf k+1}\}$, $a\ne0$, $\mathsf k\ge1$, satisfy these assumptions. They are normal, being two-dimensional hypersurfaces with an isolated singularity, and have multiplicity $2$. For $\mathsf k\ge2$ the tangent cone $\{xy=0\}$ is reducible and the surface is not metrically conical \cite{BFN}. In Section~\ref{sec:es} we set $m=\mathsf k+1$.

\tema{Metric, measure and notation}On $X^*$ we consider the induced Riemannian metric, the Riemannian measure $\tau$ of the induced metric, which coincides with the Hausdorff measure $\mathcal H^{2n}$ of $\R^{2N}$ restricted to $X^*$, and the operator $\Delta=\operatorname{div}\nabla$. We set, including also the annuli $A(s,t)$,
\[
\rho=|x|,\quad\Omega_r=X\cap\{0<\rho<r\},\quad L_r=X\cap\{\rho=r\},\quad A(s,t)=X\cap\{s<\rho<t\},
\]
and $\osc_Su=\sup_Su-\inf_Su$. We denote by $\dd S$ the induced measure on regular hypersurfaces. Functions are real valued. The letters $C$, $c$ denote positive constants depending only on the germ and on the indicated data, which may change from one formula to the next.

\tema{Subanalytic assumptions of \cite{M2}}The germ $X$ satisfies the assumptions of \cite[Sections~1.1 and~2]{M2}. In \cite{M2}, $X$ is a subanalytic subset of $\R^{2N}=\C^N$ of dimension $d\ge2$ with an isolated singularity at $0$: for some $r>0$, $X\cap B(0,r)$ is closed in $B(0,r)$ and $X\cap B(0,r)\setminus\{0\}$ is an analytic submanifold of dimension $d$; moreover, the link is connected. A complex analytic germ with an isolated singularity is semianalytic, hence subanalytic, and its link is connected because $X^*$ is. From these assumptions \cite[Section~2.1]{M2} derives the Whitney condition at $0$, the estimate $|\nabla\rho|\ge1/2$ near $0$, the product structure $X\cap B(0,r_0)\setminus\{0\}\cong L_{r_0}\times(0,r_0)$ and the estimate $\mathcal H^{d-1}(L_r)\le Cr^{d-1}$. We fix a representative closed in a ball of $\C^N$ of radius larger than $r_0>0$, with $r_0$ such that $\rho$ has no critical points on $X\cap\{0<\rho\le r_0\}$ and $\Omega_r$ is connected for $0<r\le r_0$.

\tema{Dirichlet energy}For an open set $U\subset X^*$ and $f\in W^{1,2}_{\rm loc}(U)$ we set
\[
\mathcal E_U(f)=\int_U|\nabla f|^2\,\dd\tau ,
\]
the Dirichlet energy of $f$ on $U$; we say that $f$ has finite energy on $U$ if $\mathcal E_U(f)<\infty$.

\tema{Green function}Let $D$ be a connected, relatively compact open subset of $X^*$ with smooth nonempty boundary, or the interior of a compact connected Riemannian manifold of dimension $d\ge2$ with smooth nonempty boundary, and let $y\in D$. The \emph{Green function} of $D$ with pole $y$ is the unique function $G_D(\cdot,y)$, positive, harmonic in $D\setminus\{y\}$, continuous on $\overline D\setminus\{y\}$ and vanishing on $\partial D$, such that $-\Delta G_D(\cdot,y)=\delta_y$ in the sense of distributions. Near $y$,
\[
G_D(x,y)=\frac{1+o(1)}{(d-2)\,\sigma_{d-1}}\,\operatorname{dist}(x,y)^{2-d}\quad(d\ge3),\quad G_D(x,y)=\frac{1+o(1)}{2\pi}\log\frac1{\operatorname{dist}(x,y)}\quad(d=2),
\]
and for every $h$ harmonic in $D$ and continuous on $\overline D$ the Poisson formula $h(y)=\int_{\partial D}h\,\partial_\nu G_D(\cdot,y)\,\dd S$ holds, with $\nu$ the inward unit normal. On $\Omega_R$ the Green function $G(\cdot,y)$ is the limit of the functions $G_{A(\varepsilon,R)}(\cdot,y)$ (Lemma~\ref{lem:green}), and $G_R$ is the generator of flux $1$ of $\mathcal K_R$ (Section~\ref{sec:prof}).

\tema{Flux}If $U$ is harmonic on $\Omega_R$ and $0<r<R$, we set
\[
F_r(U)=\int_{L_r}\partial_\nu U\,\dd S,
\]
with $\nu$ the normal pointing toward $0$ \cite[Definition~2.5]{M3}. By the divergence theorem on the annuli $A(r_1,r_2)$ this value does not depend on $r$; it is denoted by $F(U)$ and called the \emph{flux} of $U$. If $U$ is smooth up to $L_R$, the flux can also be computed on $L_R$, $F(U)=\int_{L_R}\partial_\nu U\,\dd S$, without $U$ having to vanish on $L_R$. The same definition, with the same invariance, applies to harmonic functions on an annulus $A(s,t)$ and to the links $L_r$, $s<r<t$.

\tema{Capacity of the vertex and maximum principle}We use the following two facts, proved in \cite{M2}: the vertex has zero capacity, and bounded harmonic functions satisfy the maximum principle.

\begin{lem}[{\cite[Lemmas 2.7 and 2.9]{M2}}]\label{lem:max}
The vertex has zero capacity: there are Lipschitz functions $\eta_j\colon\Omega_{r_0}\to[0,1]$, equal to $1$ near $0$, vanishing for $\rho\ge t_j$, $t_j\to0$, with energy tending to zero. If $u$ is bounded harmonic on $\Omega_R$, $R\le r_0$, and $0<r<R$, then $\sup_{\Omega_r}u=\max_{L_r}u$ and $\inf_{\Omega_r}u=\min_{L_r}u$.
\end{lem}

\noindent In particular $\osc_{\Omega_r}u=\osc_{L_r}u$.

\subsection*{Minimality and mean value}\addcontentsline{toc}{subsection}{Minimality and mean value}
We shall use two classical facts on complex submanifolds of $\C^N$: the coordinates of the ambient space are harmonic on $X^*$ (Lemma~\ref{lem:min}), and nonnegative subharmonic functions satisfy a mean value inequality on Euclidean balls (Lemma~\ref{lem:vm}; \cite[Corollary~1]{CLY}). We include the proofs, since the explicit constants are needed.

\tema{Holomorphic coordinates}Let $p\in X^*$ and let $F\colon U\to X^*$, $U\subset\C^n$ open, be a holomorphic parametrization of a neighborhood of $p$. We set
\[
h_{j\bar k}=\sum_{\alpha=1}^N\frac{\partial F^\alpha}{\partial w_j}\,\overline{\frac{\partial F^\alpha}{\partial w_k}},\qquad H=(h_{j\bar k})_{j,k},\qquad h^{j\bar k}=(H^{-1})_{kj},
\]
so that $\sum_kh^{j\bar k}h_{l\bar k}=\delta_{jl}$.

\begin{lem}[Minimality]\label{lem:min}
The induced metric on $X^*$ is K\"ahler, with K\"ahler form $\omega=\frac{\mathsf i}2\sum h_{j\bar k}\,\dd w_j\wedge\dd\bar w_k=\frac{\mathsf i}2\,\partial\bar\partial|F|^2$, and
\[
\dd\tau=\det H\,\dd\lambda(w),\qquad \Delta u=4\sum_{j,k}h^{j\bar k}\,\frac{\partial^2u}{\partial w_j\,\partial\bar w_k}=4\operatorname{tr}\Bigl(H^{-1}\Bigl(\frac{\partial^2u}{\partial w_j\,\partial\bar w_k}\Bigr)_{j,k}\Bigr).
\]
In particular $\dd\tau=\omega^n/n!$ on $X^*$ (Wirtinger's formula), where $\omega$ is the restriction to $X^*$ of $\frac{\mathsf i}2\,\partial\bar\partial|x|^2$. The coordinates of the ambient space, together with their real and imaginary parts, are harmonic on $X^*$, and for every $y\in\C^N$
\begin{equation}\label{eq:rho2}
\Delta|x-y|^2=2d .
\end{equation}
\end{lem}
\begin{proof}
The formulas for $\omega$, $\dd\tau$ and $\Delta$ are those of a K\"ahler metric with matrix $(h_{j\bar k})$ in the coordinates $w$. The components of $F$ are holomorphic, so $\partial_{\bar k}F^\alpha=0$ and $\Delta F^\alpha=\Delta\overline{F^\alpha}=0$. Moreover $\partial_{\bar k}\partial_j|F-y|^2=\sum_\alpha\partial_jF^\alpha\,\overline{\partial_kF^\alpha}=h_{j\bar k}$, whence $\Delta|F-y|^2=4\operatorname{tr}(H^{-1}H)=4n=2d$.
\end{proof}

\tema{Geometric interpretation}In geometric terms, the harmonicity of the coordinates is equivalent to the vanishing of the mean curvature: $X^*$ is a minimal submanifold of $\C^N=\R^{2N}$.

\begin{lem}[Mean value]\label{lem:vm}
Let $p\in X^*$ and $0<s\le\rho(p)/2$, with $\rho(p)+s<r_0$. If $v\ge0$ is continuous and subharmonic on $X\cap B(p,s)$, then
\[
v(p)\le\frac1{\omega_ds^d}\int_{X\cap B(p,s)}v\,\dd\tau ,
\]
where $B(p,s)$ is the ball of $\C^N$ and $\omega_d$ is the volume of the unit ball of $\R^d$.
\end{lem}
\begin{proof}
Let $q(x)=|x-p|$ and, for $0<t<s$, $I(t)=\int_{X\cap B(p,t)}v\,\dd\tau$. If $t$ is a regular value of $q$, the function $\phi_t=(t^2-q^2)_+$ has compact support and, by \eqref{eq:rho2},
\[
\Delta\phi_t=-2d\,\mathbf 1_{\{q<t\}}\,\dd\tau+2t\,|\nabla q|\,\dd S|_{\{q=t\}}
\]
in the sense of distributions. Approximating the positive part by smooth convex functions we obtain $\int v\,\Delta\phi_t\ge0$, that is,
\[
2d\,I(t)\le2t\int_{X\cap\{q=t\}}v\,|\nabla q|\,\dd S .
\]
The function $q^2$ is analytic and is not constant on any open set, since $\Delta q^2=2d$: its critical points form a null set, and by the coarea formula \cite[3.2.22]{Fed} $I$ is absolutely continuous with $I'(t)=\int_{\{q=t\}}v\,|\nabla q|^{-1}\dd S$ for almost every $t$. Since $|\nabla q|\le1$, it follows that $2d\,I(t)\le2t\,I'(t)$. Hence $t^{-d}I(t)$ is nondecreasing, and as $t\to0$ it tends to $\omega_dv(p)$, because $X$ is smooth at $p$.
\end{proof}

\section{Weighted energy and a Poincar\'e criterion}\label{sec:crit}
Proposition~\ref{prop:en} only uses that $X^*$ is minimal, that $d\ge3$ and that
\begin{equation}\label{eq:vol}
V_0:=\sup_{0<r\le r_0}r^{-d}\,\tau(\Omega_r)<\infty ,
\end{equation}
which follows from \cite[Lemma~2.3 and Section~2.1]{M2}.

\begin{prop}[Weighted energy]\label{prop:en}
Let $u$ be bounded harmonic on $\Omega_R$, $R\le r_0$. Then
\[
\int_{\Omega_{R/2}}\rho^{2-d}|\nabla u|^2\,\dd\tau\le C\,(\osc_{\Omega_R}u)^2 ,
\]
with $C$ depending only on $d$ and $V_0$.
\end{prop}
\begin{proof}
Let $\omega=\osc_{\Omega_R}u$; up to an additive constant, $|u|\le\omega$. By \eqref{eq:rho2} with $y=0$ we have, for $G=\rho^{2-d}$,
\[
\Delta G=-d(d-2)\,\rho^{-d}\bigl(1-|\nabla\rho|^2\bigr)\le0 .
\]
Let $0<4\varepsilon<R$ and let $\chi$ be a Lipschitz function of $\rho$ with values in $[0,1]$, vanishing for $\rho\le\varepsilon$ and for $\rho\ge3R/4$, equal to $1$ for $2\varepsilon\le\rho\le R/2$, with $|\nabla\chi|\le1/\varepsilon$ for $\rho<2\varepsilon$ and $|\nabla\chi|\le4/R$ for $\rho>R/2$. With the test function $G\chi^2u$,
\[
\int G\chi^2|\nabla u|^2=\frac12\int u^2\chi^2\,\Delta G+\int u^2\chi\langle\nabla\chi,\nabla G\rangle-2\int G\chi u\langle\nabla\chi,\nabla u\rangle .
\]
The first term on the right is nonpositive and the last one is at most $(1/2)\int G\chi^2|\nabla u|^2+2\int Gu^2|\nabla\chi|^2$. Therefore
\[
\int G\chi^2|\nabla u|^2\le2\int u^2\chi|\nabla\chi||\nabla G|+4\int Gu^2|\nabla\chi|^2 .
\]
On $\{\varepsilon<\rho<2\varepsilon\}$ the integrands on the right are at most $C\omega^2\varepsilon^{-d}$, on $\{R/2<\rho<3R/4\}$ at most $C\omega^2R^{-d}$. By \eqref{eq:vol} the right-hand side is at most $C\omega^2$, and we conclude by letting $\varepsilon$ tend to zero.
\end{proof}

\noindent We fix $\mathsf Q\ge4$, $r_1\le r_0/(2\mathsf Q)$ and $r_j=2^{1-j}r_1$ for $j\ge1$. The parameter $\mathsf Q$ is not fixed once and for all: in Proposition~\ref{prop:cor} it depends on the germ, through the choice of projections, and in Lemma~\ref{lem:resto} we take $\mathsf Q=16$. The condition $\mathsf Q\ge4$ ensures that the annulus $A(r_j/\mathsf Q,\mathsf Q r_j)$ contains $A(r_j/2,2r_j)$ with a margin; the constants depend on $\mathsf Q$.

\begin{teo}[Poincar\'e criterion]\label{teo:crit}
Let $u$ be bounded harmonic on $\Omega_{r_0}$, let $J\ge1$, and let $\Lambda_j\ge1$, $\epsilon_j\ge0$, $j\ge J$, be numbers such that, with $\omega_j=\osc_{\Omega_{\mathsf Q r_j}}u$,
\begin{equation}\label{eq:ip}
\inf_{c\in\R}\int_{A(r_j/2,2r_j)}|u-c|^2\,\dd\tau\le\Lambda_j\,r_j^2\int_{A(r_j/\mathsf Q,\mathsf Q r_j)}|\nabla u|^2\,\dd\tau+\epsilon_j\,\omega_j^2\,r_j^d .
\end{equation}
Then for every $J'\ge J$
\[
\bigl(\osc_{\Omega_{r_{J'}}}u\bigr)^2\sum_{j=J}^{J'}\frac1{\Lambda_j}\le C\Bigl(1+\sum_{j=J}^{J'}\frac{\epsilon_j}{\Lambda_j}\Bigr)\bigl(\osc_{\Omega_{2\mathsf Q r_J}}u\bigr)^2,
\]
with $C$ depending only on $d$, $V_0$ and $\mathsf Q$.
\end{teo}
\begin{proof}
Let $E_j=r_j^{2-d}\int_{A(r_j/\mathsf Q,\mathsf Q r_j)}|\nabla u|^2\dd\tau$. A point belongs to at most $2\log_2\mathsf Q+1$ of the annuli $A(r_j/\mathsf Q,\mathsf Q r_j)$, on which $r_j^{2-d}\le\mathsf Q^{d-2}\rho^{2-d}$. Proposition~\ref{prop:en} with $R=2\mathsf Q r_J$ gives $\sum_{j\ge J}E_j\le C(\osc_{\Omega_{2\mathsf Q r_J}}u)^2$. Let $c_j$ be the mean of $u$ on $A(r_j/2,2r_j)$, which realizes the infimum in \eqref{eq:ip}. The function $(u-c_j)^2$ is subharmonic. If $p\in L_{r_j}$, then $X\cap B(p,r_j/2)\subset A(r_j/2,2r_j)$, and by Lemma~\ref{lem:vm}
\[
|u(p)-c_j|^2\le C\,r_j^{-d}\int_{A(r_j/2,2r_j)}|u-c_j|^2\,\dd\tau\le C\bigl(\Lambda_jE_j+\epsilon_j\omega_j^2\bigr).
\]
For $J\le j\le J'$, Lemma~\ref{lem:max} gives $\osc_{\Omega_{r_{J'}}}u\le\osc_{\Omega_{r_j}}u=\osc_{L_{r_j}}u$, hence $(\osc_{\Omega_{r_{J'}}}u)^2\le C(\Lambda_jE_j+\epsilon_j\omega_j^2)$. We divide by $\Lambda_j$ and sum, using $\omega_j\le\osc_{\Omega_{2\mathsf Q r_J}}u$.
\end{proof}

\begin{cor}[Logarithmic constant]\label{cor:log}
Assume that there are $C_*$, $\vartheta>0$ and $J_*$, independent of $u$, such that \eqref{eq:ip} holds with $\Lambda_j=C_*j$ and $\epsilon_j=C_*r_j^\vartheta$ for every $j\ge J_*$ and every bounded harmonic $u$ on $\Omega_{r_0}$. Then there are $\alpha>0$ and $C$ such that every bounded harmonic $u$ on $\Omega_{r_0}$ has a limit $u(0)$ at $0$ and
\[
|u(p)-u(0)|\le C\,\osc_{\Omega_{r_0}}u\,\bigl(\log(1/\rho(p))\bigr)^{-\alpha}\qquad\text{for }\rho(p)\text{ small}.
\]
\end{cor}
\begin{proof}
Let $W_j=\osc_{\Omega_{r_j}}u$ and let $l\ge\log_2(2\mathsf Q)$ be an integer, so that $\Omega_{2\mathsf Q r_J}\subset\Omega_{r_{J-l}}$ for $J>l$. The series $\sum_jr_j^\vartheta/j$ converges and $\sum_{j=J}^{KJ}j^{-1}\ge\log K$. Let $C_T$ be the constant of Theorem~\ref{teo:crit} and $K\ge2$ an integer with $\log K\ge8C_TC_*$. For $J$ large, $\sum_{j\ge J}r_j^\vartheta/j\le1$ and Theorem~\ref{teo:crit} gives
\[
W_{KJ}^2\le\frac{2C_TC_*}{\log K}\,W_{J-l}^2\le\frac14\,W_{J-l}^2 .
\]
The threshold for $J$ also depends on $r_1$, but the integer $K$ does not. With $i_0$ large and $i_{\nu+1}=K(i_\nu+l)$ we have $W_{i_\nu}\le2^{-\nu}W_{i_0}$ and $i_\nu\le C\,K^\nu$. Since $W_j$ is nonincreasing, $W_j\le Cj^{-\alpha}\osc_{\Omega_{r_0}}u$ with $\alpha=\log2/\log K$. The sets $\Omega_{r_j}$ are decreasing and $W_j\to0$: $u$ has a limit, and $|u(p)-u(0)|\le W_j$ if $\rho(p)<r_j$. Finally $\log(1/r_j)\le Cj$.
\end{proof}

\section{Linear projections and one-dimensional slices}\label{sec:proj}
This section collects the properties of generic linear projections used in the sequel. Lemma~\ref{lem:proj} and Remark~\ref{oss:graf} are classical; we give the proofs in the form we need, with the quantitative estimates required in Section~\ref{sec:lim}. Lemma~\ref{lem:conn} adapts a standard monodromy argument to the connectedness of one-dimensional slices.

Let $N$ be the dimension of the ambient space and $n=\dim_\C X$. Let $\pi\colon\C^N\to\C^n$ be linear, and write $\pi=(\zeta,w)$ with $\zeta\in\C^{n-1}$ and $w\in\C$. The restriction to $X$ is still denoted by $\pi$. For fixed $\zeta$, $w$ is the coordinate on the slices $X\cap\pi^{-1}(\{\zeta\}\times\C)$, of complex dimension one. The following lemma selects the projections that are finite on the germ, with $|\pi|$ comparable to $\rho$, and controls the position and the separation of their critical values.

\begin{lem}\label{lem:proj}
The set of linear maps $\pi$ for which the following properties hold near $0$ is dense.
\begin{enumerate}[label=(\roman*)]
\item $c\rho\le|\pi|\le C\rho$ on $X$; $\pi$ is a finite open map on $X^*$, of degree $\mu$.
\item Let $D_\pi$ be the closure of the image of the critical locus of $\pi|_{X^*}$. It is either empty or an analytic hypersurface of $\C^n$, and $|w|\le K|\zeta|$ on it.
\item There are an integer $p\ge0$ and a holomorphic function $\mathsf D\not\equiv0$ on a neighborhood of $0$ in $\C^{n-1}$ such that, if $\mathsf D(\zeta)\ne0$ and $\zeta\neq0$, the set $\{w:(\zeta,w)\in D_\pi\}$ has exactly $p$ elements $b_1(\zeta),\dots,b_p(\zeta)$, and $\prod_{i\ne j}|b_i-b_j|=|\mathsf D(\zeta)|$.
\item For every $C_1>0$ there are $M$, $\vartheta>0$ and, for $r$ small, a measurable set $\mathcal B_r\subset\{|\zeta|<C_1r\}$ of measure at most $Cr^{2(n-1)+\vartheta}$ such that $|b_i(\zeta)-b_j(\zeta)|\ge c\,r^{M}$ for $i\ne j$ and $\zeta\in\{|\zeta|<C_1r\}\setminus\mathcal B_r$.
\end{enumerate}
\end{lem}
\begin{proof}
Let $\mathcal T$ be the support of the tangent cone of $X$ at $0$; it has pure dimension $n$ \cite[Theorem~4.10]{Tw}. Let $\mathbb P(\mathcal T)\subset\mathbb P^{N-1}$ be its projectivization, that is, the set of complex lines through $0$ contained in $\mathcal T$; since $\mathcal T$ is a cone, $\mathbb P(\mathcal T)$ is a projective algebraic set of pure dimension $n-1$. The pairs consisting of a direction $[v]\in\mathbb P(\mathcal T)$ and a linear map $\pi$ with $\pi(v)=0$ form an algebraic set of dimension at most $(n-1)+(nN-n)<nN$. Its projection to the space of maps $\pi$ is closed, so the set of $\pi$ with $\ker\pi\cap\mathcal T=\{0\}$ is open and dense. For such $\pi$ the estimate in (i) holds: if $x_j\in X^*$, $x_j\to0$ and $\pi(x_j)/|x_j|\to0$, a limit point of $x_j/|x_j|$ would be a unit vector in $\ker\pi\cap\mathcal T$.

In what follows we fix a representative of $X$ in a ball and restrict the target to a ball whose preimage stays away from the boundary, as the previous estimate allows. On this preimage $\pi$ is proper (see also \cite[Ch.~II, Corollary~4.11]{Dem}), and its fibers, being compact analytic sets, are finite. Let $x\in X^*$ and $y=\pi(x)$. We choose relatively compact, pairwise disjoint neighborhoods of the points of the finite fiber $\pi^{-1}(y)$; since $\pi$ is proper, there is a connected neighborhood $V$ of $y$ whose preimage is contained in their union. The restriction of $\pi$ to the part of this preimage containing $x$ is proper over $V$, with finite fibers. By Remmert's theorem \cite[Ch.~II, Theorem~8.8]{Dem} its image is an analytic subset of $V$, of dimension $n$ because the restriction is finite \cite[Ch.~II, Lemma~8.1]{Dem}; since $V$ is connected, the image is $V$. Hence $\pi$ is open on $X^*$, and by properness it is surjective onto the target. The degree $\mu$ is the number of points of a generic fiber.

Let $f_1,\dots,f_q$ be generators of the ideal of the reduced germ $X$. At points of $X^*$ their differentials span the conormal space. The critical locus of $\pi|_{X^*}$, together with $0$, is therefore the analytic subset of $X$ defined by the vanishing of the minors of order $N$ of the matrix formed by $\dd f_1,\dots,\dd f_q$ and by the $n$ rows of $\pi$. Away from $0$ it is either empty or of codimension $1$, being locally the zero set of a determinant that does not vanish identically. In the first case $D_\pi=\emptyset$. In the second case its image is analytic of pure dimension $n-1$ by the theorems of Remmert and Remmert--Stein \cite[Ch.~II, Theorems~8.7 and~8.8]{Dem}. After a linear automorphism of $\C^n$ arbitrarily close to the identity, which does not affect the condition on $\ker\pi$, the line $\{\zeta=0\}$ is not contained in the tangent cone of $D_\pi$; (ii) follows by considering normalized sequences, with $K\ge1$.

If $D_\pi=\emptyset$ we set $p=0$, $\mathsf D=1$. Otherwise we take a reduced equation of $D_\pi$, namely the product of the distinct irreducible factors of a defining equation. By the Weierstrass preparation theorem \cite[Ch.~II, Theorem~2.1]{Dem} it is, up to a unit, a monic polynomial in $w$ of degree $p$. Outside the image in $\C^{n-1}$ of the singular points of $D_\pi$ and of the points where the projection to $\zeta$ is not a local isomorphism, which is a proper analytic set, $D_\pi$ is locally the union of $p$ distinct graphs. The polynomial therefore has simple roots for generic $\zeta$, and its discriminant $\mathsf D$, with $\mathsf D=1$ if $p=1$, does not vanish identically. The equality in (iii) is the expression of the discriminant in terms of the roots, regarded as an unordered set.

In all cases we include $0$ in $\mathcal B_r$. If $\mathsf D(0)\ne0$ we take $\mathcal B_r=\{0\}$. Otherwise we choose linear coordinates $\zeta=(z',t)\in\C^{n-2}\times\C$ in which $\mathsf D(0,t)$ has finite order $m_0\ge1$. By the preparation theorem, $|\mathsf D(z',t)|\ge c\prod_{i=1}^{m_0}|t-a_i(z')|$ near $0$, where the $a_i(z')$ are the roots repeated according to multiplicity. Let $\mathcal B_r=\{|\zeta|<C_1r:\ |\mathsf D(\zeta)|<r^{m_0+1}\}$. If $(z',t)\in\mathcal B_r$, then $|t-a_i(z')|\le Cr^{1+1/m_0}$ for at least one $i$; for every $z'$ the set of such $t$ has measure at most $Cr^{2+2/m_0}$, and integrating in $z'$ we obtain the estimate with $\vartheta=2/m_0$; for $n=2$ the variable $z'$ is absent and the estimate is already proved. Outside $\mathcal B_r$, since the differences $b_i-b_j$ are bounded, (iii) gives $|b_i-b_j|^2\ge c\,r^{m_0+1}$.
\end{proof}

\begin{oss}\label{oss:graf}
Let $\pi$ be as in Lemma~\ref{lem:proj}. If $\mathcal T$ is the support of the tangent cone, which has dimension $n$, then $\ker\pi\cap\mathcal T=\{0\}$, hence $\dim\ker\pi=N-n$ and $\pi$ is surjective. Let $E=(\ker\pi)^\perp$, let $P\colon\C^N\to E$ be the orthogonal projection and $L=\pi|_E\colon E\to\C^n$, which is a linear isomorphism. Since $x-P(x)\in\ker\pi$, we have $\pi=L\circ P$. Outside $\pi^{-1}(D_\pi)$ the restriction $P|_{X^*}$ is therefore a local biholomorphism. In orthonormal coordinates $x=(\xi,x'')$, with $\xi\in E\cong\C^n$ and $x''\in\ker\pi$, the manifold $X^*$ is locally the graph $x''=\varphi(\xi)$ of a holomorphic map $\varphi$. The parametrization $F(\xi)=(\xi,\varphi(\xi))$ in Lemma~\ref{lem:min} gives
\[
h_{j\bar k}=\delta_{jk}+\sum_\beta\frac{\partial\varphi^\beta}{\partial\xi_j}\,\overline{\frac{\partial\varphi^\beta}{\partial\xi_k}} .
\]
In particular $h\ge I$ and $\dd\tau\ge\dd\lambda(\xi)$: the projection $P$ does not increase lengths.
\end{oss}

The slices $X\cap\pi^{-1}(\{\zeta\}\times\C)$ are the curves to which Proposition~\ref{prop:riv} will be applied. Lemma~\ref{lem:conn} shows that for generic $\zeta$ they are connected and that $w$ makes them branched coverings of a disc.

Let $\pi=(\zeta,w)$ be as in Lemma~\ref{lem:proj}, with $\zeta\in\C^{n-1}$ and $w\in\C$; for $x\in X$ we write $\zeta(x)$ and $w(x)$ for the components of $\pi(x)$. Let $s_0$, $\eta_0>0$ be small, with $2K\eta_0<s_0$ and $\pi^{-1}(0)=\{0\}$, such that the polydisc $\{|\zeta|<\eta_0,\ |w|<s_0\}$ is relatively compact in the target on which $\pi$ is proper. We set $\mathcal B=\{\zeta\in\C^{n-1}:|\zeta|<\eta_0\}$ and
\[
W=X\cap\{\zeta\in\mathcal B,\ |w|<s_0\},\qquad\mathcal C_\zeta(s)=\{x\in W:\ \zeta(x)=\zeta,\ |w(x)|<s\}.
\]

\begin{lem}[Connectedness of the slices]\label{lem:conn}
There is a proper analytic subset $F\subset\mathcal B$, containing $0$, such that, for $\zeta\in\mathcal B\setminus F$ and $2K|\zeta|<s\le s_0$, $\mathcal C_\zeta(s)$ is a connected Riemann surface and $w\colon\mathcal C_\zeta(s)\to\{|w|<s\}$ is a branched covering of degree $\mu$ with branch values among the $b_i(\zeta)$.
\end{lem}
\begin{proof}
\emph{Step 1: $W\setminus\{0\}$ is connected.} Let $W'$ be one of its connected components, which is open and closed in $W\setminus\{0\}$. The restriction $\pi\colon W'\to(\mathcal B\times\{|w|<s_0\})\setminus\{0\}$ is proper and open, hence surjective, since the target is connected. By (i) the closure of $W'$ contains $0$. For $\varepsilon$ small, $\Omega_\varepsilon$ is connected, contained in $W\setminus\{0\}$, and meets every component; hence the component is unique.

\emph{Step 2: the set $F$.} Let $F_1$ be the image under $\zeta$ of the critical points of $\zeta|_{W\setminus\{0\}}$. These are also critical for $\pi$ and, together with $0$, form the analytic set defined by the minors of order $N-1$ of the matrix formed by $\dd f_1,\dots,\dd f_q$ and by the $n-1$ rows of $\zeta$. Their image under $\pi$ is analytic and contained in $D_\pi\cup\{0\}$, on which the projection to $\mathcal B$ is proper and finite because $|w|\le K|\zeta|<s_0/2$. Hence $F_1\cup\{0\}$ is analytic; by Sard's theorem it has measure zero. Let $F=F_1\cup\{0\}\cup\{\mathsf D=0\}$. For $\zeta\in\mathcal B\setminus F$ the slice $\mathcal C_\zeta(s_0)$ is smooth of dimension $1$, and $\mathcal B^\circ=\mathcal B\setminus F$ is connected.

\emph{Step 3: monodromy.} Let $Y^\circ=\{(\zeta,w):\zeta\in\mathcal B^\circ,\ |w|<s_0\}\setminus D_\pi$. The projection $Y^\circ\to\mathcal B^\circ$ is a locally trivial topological fiber bundle: the fiber is the disc $\{|w|<s_0\}$ minus the $p$ distinct points $b_i(\zeta)$, which depend continuously on $\zeta$ and have modulus less than $s_0/2$. We fix $w_*$ with $s_0/2<|w_*|<s_0$; then $\zeta\mapsto(\zeta,w_*)$ is a section. Therefore, for every $\zeta\in\mathcal B^\circ$, the group $\pi_1(Y^\circ,(\zeta,w_*))$ is generated by the image of the fundamental group of the fiber and by that of the fundamental group of the section: by the exact sequence of the fiber bundle \cite[Theorem~4.41]{Hatcher}, the image of the former is the kernel of the homomorphism onto $\pi_1(\mathcal B^\circ)$, which is split by the section.

The covering $\pi\colon\pi^{-1}(Y^\circ)\to Y^\circ$, of degree $\mu$, is unbranched. The space $\pi^{-1}(Y^\circ)$ is connected, because it is the complement of a proper analytic subset in the connected complex manifold $W\setminus\{0\}$. The monodromy is therefore transitive on the $\mu$ sheets. Closed paths in the section act trivially: they are contained in $\mathcal B\times\{w_*\}$, which is simply connected and does not meet $D_\pi$, since $K|\zeta|<s_0/2<|w_*|$, and over which $\pi$ is an unbranched covering. It follows that the monodromy of the fiber alone is transitive. The preimage of the fiber, that is, $\mathcal C_\zeta(s_0)$ minus finitely many points, is connected, and so is $\mathcal C_\zeta(s_0)$.

\emph{Step 4: smaller radii.} Let $2K|\zeta|<s<s_0$ and $s/2<s'<s$. The branch values have modulus less than $s/2$. The retraction of $\{|w|<s_0\}$ onto $\{|w|\le s'\}$ sending $w$ to $s'w/|w|$ for $|w|>s'$ lifts, since $\{s/2<|w|<s_0\}$ contains no branch values, to a continuous map of $\mathcal C_\zeta(s_0)$ onto $\mathcal C_\zeta(s)\cap\{|w|\le s'\}$ equal to the identity where $|w|\le s'$. The latter set is therefore connected, and every point of $\mathcal C_\zeta(s)$ is joined to it by the lift of a radial segment.
\end{proof}

\begin{oss}
The assumption that $X^*$ is connected enters only in Step~1. If $X^*$ has several components, the monodromy of the fiber has one orbit for each component. The proof uses no Lefschetz-type theorem and does not require the slices of $X$ by subspaces through $0$ to be irreducible.
\end{oss}

\section{A Poincar\'e inequality on branched coverings of the disc}\label{sec:riv}
For a Riemann surface $\mathcal S$ and $f\in C^\infty(\mathcal S)$ we set
\[
\mathcal E_{\mathcal S}(f)=\int_{\mathcal S}\dd f\wedge{*\,\dd f}=\int_{\mathcal S}|\nabla_gf|^2\,\dd A_g ,
\]
the Dirichlet energy of $f$ on $\mathcal S$, where $g$ is any conformal metric; in a local coordinate $w=w_1+\mathsf iw_2$ we have $\mathcal E_{\mathcal S}(f)=\int(f_{w_1}^2+f_{w_2}^2)\,\dd w_1\,\dd w_2$. In real dimension $2$ the energy depends only on the conformal structure. If $\mathcal S$ is a slice $\mathcal C_\zeta$ with the induced metric, $\mathcal E_{\mathcal S}(f)$ coincides with the energy $\mathcal E_\zeta$ in the proof of Proposition~\ref{prop:cor}.

If $q\colon\mathcal S\to\{w\in\C:|w|<2R\}$ is a proper holomorphic map, let $\dd A=q^*(\dd\lambda)$ be the pull-back under $q$ of the Lebesgue measure $\dd\lambda$ of $\C$. In a local coordinate $z$ on $\mathcal S$ we have $\dd A=|q'(z)|^2\,\dd\lambda(z)$: it is the area of the conformal metric $q^*|\dd w|^2$, degenerate at the critical points of $q$. Every $w$ has exactly $\deg q$ preimages counted with multiplicity, and for every nonnegative Borel function $\varphi$
\[
\int_{\mathcal S}\varphi\circ q\,\dd A=\deg q\int_{\{|w|<2R\}}\varphi\,\dd\lambda ;
\]
in particular $\int_{\mathcal S}\dd A=4\pi R^2\deg q$.

\begin{prop}\label{prop:riv}
Let $\mu\ge1$ and $p\ge0$ be integers, and let $q\colon\mathcal S\to\{w\in\C:|w|<2R\}$ be a proper holomorphic map of degree at most $\mu$ from a connected Riemann surface, with branch values contained in a set $B\subset\{|w|<R\}$ of at most $p$ points, at mutual distance at least $\delta R$, $0<\delta\le1/4$. Let $\dd A$ be as above. For every $f\in C^\infty(\mathcal S)$ with $\mathcal E_{\mathcal S}(f)<\infty$, with no assumption on the behavior of $f$ near the boundary of $\mathcal S$,
\[
\inf_{c\in\R}\int_{\mathcal S}|f-c|^2\,\dd A\le C\,\log(1/\delta)\,R^2\,\mathcal E_{\mathcal S}(f),
\]
where $C=C(\mu,p)$ depends only on $\mu$ and $p$, and the infimum is taken over real constants $c$. In particular $f\in L^2(\dd A)$, and the infimum is attained when $c$ is the mean of $f$ with respect to $\dd A$.
\end{prop}
\noindent The proof decomposes $\mathcal S$ into pieces of two types, on which a Poincar\'e inequality with controlled constant holds (Lemma~\ref{lem:pezzi}), and connects the means along a tree of at most $C(p)$ pieces (Lemma~\ref{lem:dec}). The factor $\log(1/\delta)$ comes from the annuli of the pieces of type (a), whose modulus is at most $\log(C/\delta)$.

\noindent For the proof we set $R=1$ and $\mathsf K(b;l,h)=\{l<|w-b|<h\}$. A \emph{piece} is a connected component of the preimage under $q$ of one of the following sets.
\begin{itemize}
\item \emph{Type} (a), \emph{of scale $h$}: an annulus $\mathsf K(b;l,h)$ with $h\ge2l$, containing no point of $B$.
\item \emph{Type} (b), \emph{of scale $s$}: a disc of radius $2s$ minus at most $p$ closed discs of radii between $c_ps$ and $s$, containing no point of $B$, in which the mutual distances of the removed discs and their distances from the boundary are at least $c_ps$; or a disc of radius $2s$ containing exactly one point of $B$, at distance less than $s$ from the center. Here $c_p>0$ depends only on $p$.
\end{itemize}
The sets of type (a) and (b) are subsets of the disc $\{|w|<2\}$; the pieces, denoted by $T$, are subsets of $\mathcal S$, and a piece is said to be of type (a) or (b) according to the type of the set it lies over. For a piece $T$ we set $A(T)=\int_T\dd A$ and $\mathcal E_T(f)=\int_T\dd f\wedge{*\,\dd f}$. In the proof of Lemma~\ref{lem:dec} the letter $\mathsf U$ denotes the discs of the base on which the recursion is carried out.

\begin{lem}[Estimates on the pieces]\label{lem:pezzi}
\begin{enumerate}[label=(\roman*)]
\item If $T$ is of type \emph{(a)} and $a_1$, $a_2$ are the means of $f$ with respect to $\dd\log|w-b|\,\dd\arg(w-b)$ on the parts of $T$ over $\mathsf K(b;l,2l)$ and $\mathsf K(b;h/2,h)$, then
\[
|a_1-a_2|^2\le C\bigl(1+\log(h/l)\bigr)\mathcal E_T(f),\qquad\int_T|f-a_2|^2\,\dd A\le C\,h^2\,\mathcal E_T(f).
\]
\item If $T$ is of type \emph{(b)}, then $\inf_c\int_T|f-c|^2\,\dd A\le C\,s^2\,\mathcal E_T(f)$.
\end{enumerate}
\end{lem}
\begin{proof}
(i) $T$ is a cyclic covering of degree $e\le\mu$. With $\sigma=\log|w-b|$ and $\theta\in\R/2\pi e\mathbb Z$ the energy is that of the flat cylinder and $\dd A=\exp(2\sigma)\,\dd\sigma\dd\theta$. Let $\mathsf m(\sigma)$ be the mean of $f$ on the circle at height $\sigma$ of the cylinder. By the Cauchy--Schwarz inequality
\[
|\mathsf m(\sigma)-\mathsf m(\sigma')|^2\le\frac{|\sigma-\sigma'|}{2\pi e}\,\mathcal E_T(f).
\]
Averaging, we obtain the first estimate and $|\mathsf m(\sigma)-a_2|^2\le C(1+\log h-\sigma)\mathcal E_T(f)$. On the circles the Poincar\'e inequality has constant $e^2$. Therefore
\[
\int_T|f-a_2|^2\dd A\le C\mathcal E_T(f)\Bigl(h^2+\int_{-\infty}^{\log h}\exp(2\sigma)(1+\log h-\sigma)\,\dd\sigma\Bigr)\le C\,h^2\,\mathcal E_T(f).
\]

(ii) We rescale to $s=1$. In the first case, for each number of holes, the admissible centers and radii form a compact set. In a neighborhood of each configuration the domains are diffeomorphic through diffeomorphisms that move the holes within disjoint collars, with derivatives uniformly bounded together with those of the inverses. Finitely many reference domains therefore suffice. Each has a finitely generated fundamental group, and for each of them the connected coverings of degree at most $\mu$ form a finite set up to isomorphism. Each covering extends, through the boundary collars, to a compact connected surface with boundary, on which the Poincar\'e inequality holds. The finitely many constants are transported by the lifted diffeomorphisms. In the second case an automorphism of the disc, with bounded distortion because the point has relative distance at most $1/2$ from the center, moves the point of $B$ to the center. The piece is conformally equivalent to the unit disc, in a coordinate $\mathsf z$ in which the covering map is $\mathsf z\mapsto\mathsf z^e$, $1\le e\le\mu$, with $e=1$ if the point is not a branch value of $q|_T$, and the measure is at most $C\,\dd^2\mathsf z$; we use the conformal invariance of the energy and the Poincar\'e inequality on the disc.
\end{proof}

\begin{lem}[Decomposition]\label{lem:dec}
The disc $\{|w|<2\}$ is the union of at most $C(p)$ sets of types \emph{(a)} and \emph{(b)}, of scale at most $1$, with $h/l\le C/\delta$ for those of type \emph{(a)}, organized in a tree in which two adjacent sets intersect in an annulus $\mathsf K(b;s',2s')$ containing no point of $B$, and in which nonadjacent sets are disjoint. If one of the two adjacent sets is of type \emph{(b)}, $s'$ is comparable to its scale; if it is of type \emph{(a)}, the annulus is one of the two terminal annuli of Lemma~\ref{lem:pezzi}\emph{(i)}.
\end{lem}
\begin{proof}
We proceed on discs $\mathsf U=\{|w-w_*|<2R_*\}$, $R_*\le1$, whose points of $B$ lie in $\{|w-w_*|<R_*\}$, starting from $w_*=0$, $R_*=1$. For the discs after the first one these points have distance at most $R_*/2$ from the center. If $B\cap\mathsf U$ has at most one point, $\mathsf U$ is of type (b). Otherwise let $s\ge\delta$ be the diameter of $B\cap\mathsf U$ and $w_0\in B\cap\mathsf U$.

\emph{First case: $s<R_*/64$.} We decompose $\mathsf U$ into
\[
\mathsf U\setminus\{|w-w_0|\le R_*/8\},\qquad\mathsf K(w_0;2s,R_*/4),\qquad\{|w-w_0|<4s\}.
\]
The first set is of type (b), the second of type (a), with $h/l=R_*/8s\le1/\delta$. The intersections are $\mathsf K(w_0;R_*/8,R_*/4)$ and $\mathsf K(w_0;2s,4s)$. To the third disc, which has parameter $2s$ and whose points of $B$ have distance at most $s$ from the center, we apply the second case.

\emph{Second case: $s\ge R_*/64$.} The distances between the points of $B\cap\mathsf U$ divided by $s$ are at most $p(p-1)/2$ numbers. Among the intervals $[100^{-j-1},100^{-j})$, $1\le j\le p(p-1)/2+1$, one contains none of them. For this $j$ let $a=100^{-j-1}$. The relation $|b-b'|<as$ is transitive on $B\cap\mathsf U$, because two distances less than $as$ give a third one less than $2as<100as$, hence less than $as$. There are at least two equivalence classes; they have diameter less than $as$ and mutual distance at least $100as$. Choosing a point $b_i$ in each class, we decompose $\mathsf U$ into
\[
\mathsf U\setminus\bigcup_i\{|w-b_i|\le4as\},\qquad\{|w-b_i|<8as\}.
\]
The first set is of type (b), since $a$ and $s/R_*$ are bounded below in terms of $p$. The others are pairwise disjoint and contained in $\mathsf U$, and intersect the first one in $\mathsf K(b_i;4as,8as)$. Each has parameter $4as$; its points of $B$ have distance less than $as$ from the center and are fewer than those of $\mathsf U$.

Every application of the first case is followed by one of the second, and the second decreases the number of points: the procedure terminates after a number of steps bounded in terms of $p$. When a disc is decomposed, the annulus connecting it to the previous set is $\{R_*<|w-w_*|<2R_*\}$ and is contained in its outer set, because the other sets of the decomposition lie in $\{|w-w_*|<R_*\}$: this follows from the bound $R_*/2$ on the distance of the points of $B$ from the center. The tree structure is preserved.
\end{proof}

\begin{proof}[Proof of Proposition~\ref{prop:riv}]
Consider the pieces over the sets of Lemma~\ref{lem:dec}: there are at most $C(\mu,p)$ of them. Two pieces over adjacent sets that intersect have in common some components of the preimage of an annulus $\mathsf K(b;s',2s')$, called collars. The graph whose vertices are the pieces and whose edges are the collars is connected, because $\mathcal S$ is connected and the pieces form an open cover of it.

To each piece $T$ we associate $c_T$: the mean $a_2$ of Lemma~\ref{lem:pezzi} for type (a), the mean of $f$ with respect to $\dd A$ for type (b). The square of the difference between the mean of $f$ on a collar of $T$ with respect to $\dd\log|w-b|\,\dd\arg(w-b)$ and $c_T$ is at most $C\log(1/\delta)\mathcal E_{\mathcal S}(f)$: for type (a) this is the first estimate of Lemma~\ref{lem:pezzi}; for type (b) we use the second part of the lemma and the fact that the collar has area at least $cs^2$ and that $\dd\log|w-b|\,\dd\arg(w-b)\le Cs^{-2}\dd A$ on it. Following the graph, $|c_T-c_{T'}|^2\le C\log(1/\delta)\mathcal E_{\mathcal S}(f)$ for every pair of pieces. For a fixed $T_0$,
\[
\int_{\mathcal S}|f-c_{T_0}|^2\dd A\le2\sum_T\Bigl(\int_T|f-c_T|^2\dd A+A(T)\,|c_T-c_{T_0}|^2\Bigr)\le C\log(1/\delta)\,\mathcal E_{\mathcal S}(f).
\]
The means used are defined for bounded $f$, and the estimates hold for locally Lipschitz functions. If $f$ is unbounded, let $f_j=\max\{-j,\min\{j,f\}\}$ and let $c_j$ be a constant for which the estimate holds. On a disc $\mathsf V_0$ relatively compact in $\mathcal S$ we have $f_j=f$ for $j$ large, hence
\[
A(\mathsf V_0)\,|c_j|^2\le2\int_{\mathsf V_0}|f|^2\,\dd A+2C\log(1/\delta)\,\mathcal E_{\mathcal S}(f)
\]
and $(c_j)$ has a convergent subsequence. We conclude by Fatou's lemma.
\end{proof}

\begin{oss}[Optimality]
The order $\log(1/\delta)$ cannot be improved. Let $\mathcal S=\{v^2=w^2-\delta^2,\ |w|<2\}$. Over $\{2\delta<|w|<2\}$ there are two distinct sheets. The function vanishing for $|w|\le2\delta$ and equal to $\pm\min\{1,\log(|w|/2\delta)/\log(1/2\delta)\}$ on the two sheets has mean zero, $L^2$ norm bounded below and energy $4\pi/\log(1/2\delta)$. The function is Lipschitz; the transitions at the radii $2\delta$ and $1$ can be smoothed in annuli free of branch values, preserving the antisymmetry between the sheets, and for each fixed $\delta$ the smooth functions so obtained approximate the given one in $L^2(\dd A)$ and in energy. The quotient therefore has the same order also in the class $C^\infty$ of Proposition~\ref{prop:riv}.
\end{oss}

\section{The limit at the vertex}\label{sec:lim}
Theorem~\ref{teo:A} follows from Corollary~\ref{cor:log} and from a logarithmic Poincar\'e estimate on annuli (Proposition~\ref{prop:cor}), which is proved using the slices of $X$ associated with the projections chosen in the first part of this section.

We first choose finitely many linear projections the sum of whose pull-back measures bounds the measure $\tau$ from above and from below, up to positive constants. Lemma~\ref{lem:G} provides in each annulus a set of measure comparable to $r^{2n}$ on which all their Jacobians are bounded below.

The decomposable elements $\dd\zeta^1\wedge\dots\wedge\dd\zeta^{n-1}\wedge\dd w$ span $\Lambda^n(\C^N)^*$, and the projections of Lemma~\ref{lem:proj} are dense. We can therefore fix $\pi_1,\dots,\pi_{k_0}$ as in Lemma~\ref{lem:proj} whose $n$-forms $\alpha_k$ span $\Lambda^n(\C^N)^*$. Let $\tau_k$ be the pull-back under $\pi_k|_{X^*}$ of the Lebesgue measure of $\C^n$ and let $\mathsf J_k$ be its density with respect to $\tau$, $\dd\tau_k=\mathsf J_k\,\dd\tau$. If $\xi$ is a unit complex $n$-vector representing $T_xX$, then $\mathsf J_k(x)=|\alpha_k(\xi)|^2$. By compactness
\begin{equation}\label{eq:plu}
c\,\tau\le\sum_k\tau_k\le C\,\tau .
\end{equation}
Since $\pi_k$ has finite degree, $\tau_k(\Omega_r)\le Cr^{2n}$; this gives \eqref{eq:vol} again.

\begin{lem}[A common set]\label{lem:G}
There is $c>0$ such that for $r$ small the set $\mathcal G_r=\{x\in A(r/2,2r):\ \mathsf J_k(x)\ge c\ \text{for every }k\}$ has measure $\tau(\mathcal G_r)\ge c\,r^{2n}$.
\end{lem}
\begin{proof}
Let $\mathcal T$ be the support of the tangent cone. Each $\pi_k|_{\mathcal T}$ is finite, hence a local isomorphism on a dense open subset of $\mathcal T$, and the preimage of the tangent cone of $D_{\pi_1}$, which is either empty or of dimension $n-1$, contains no open subset of $\mathcal T$. We choose a regular point $x_0\in\mathcal T$, with $|x_0|=1$, at which all the maps $\pi_k|_{\mathcal T}$ are local isomorphisms and such that $y_0=\pi_1(x_0)$ lies outside the tangent cone of $D_{\pi_1}$. Let $\mathsf V$ be a ball centered at $y_0$ whose closure does not contain $0$ and does not meet this cone. For $r$ small, $\mathsf V$ does not meet the discriminant of $\pi_1$ on $r^{-1}X$; the local inverses of $\pi_1$ on $\mathsf V$ are $\mu$ holomorphic maps, uniformly bounded by Lemma~\ref{lem:proj}(i).

\emph{Choice of the inverse.} By definition of the tangent cone there are $t_j\in\C\setminus\{0\}$, $t_j\to0$, and $x_j\in X$ with $x_j/t_j\to x_0$. The local inverses of $\pi_1$ on $t_j\mathsf V$, divided by $t_j$, are uniformly bounded, and by the Cauchy estimates the inverse passing through $x_j$ provides a point $x_j'$ over $t_jy_0$ with $x_j'/t_j\to x_0$. The line $\{ty_0\}$ does not meet $D_{\pi_1}$ for $0<|t|$ small. Over the punctured disc $\pi_1$ is a finite unbranched covering, and each of its components is parametrized by $\lambda\mapsto x(\lambda)$, $t=\lambda^e$, with $1\le e\le\mu$. The quotient $x(\lambda)/\lambda^e$ is holomorphic and bounded, hence has a limit as $\lambda\to0$. There are finitely many components and, by the sequence $x'_j$, one of these limits is $x_0$. Hence for every small $r>0$ there is a point $x(r)\in X$ over $ry_0$ with $x(r)/r\to x_0$ as $r\to0$. Let $\Phi_r$ be the local inverse of $\pi_1$ on $r^{-1}X$, defined on $\mathsf V$, with $\Phi_r(y_0)=x(r)/r$.

\emph{Conclusion.} Every sequence $r_j\to0$ has a subsequence along which $\Phi_{r_j}$ converges, together with its derivatives, on compact subsets of $\mathsf V$ to a holomorphic map $\Phi$ with $\pi_1\circ\Phi=\mathrm{id}$, image in $\mathcal T$ and $\Phi(y_0)=x_0$. Near $y_0$ it is the local inverse of $\pi_1|_{\mathcal T}$ through $x_0$, and it does not depend on the sequence. The densities $\mathsf J_k$ depend continuously on the tangent plane and are positive at $x_0$. We fix a ball $\mathsf V'$ centered at $y_0$, with closure in $\mathsf V$, such that $\Phi(\overline{\mathsf V'})\subset\{1/2<|x|<2\}$ and all the $\mathsf J_k$ are at least $2c>0$ on $\Phi(\overline{\mathsf V'})$. For $j$ large, $\Phi_{r_j}(\mathsf V')$ lies in the same annulus, with $\mathsf J_k\ge c$, and has measure at least $|\mathsf V'|/\|\pi_1\|^{2n}$. If the statement failed along a sequence $r_j\to0$, we would obtain a contradiction.
\end{proof}

For each projection we compare the means of $f$ on the one-dimensional slices, controlled by Proposition~\ref{prop:riv}, with the means on the unbranched region; summing over the projections we obtain the following estimate.

\begin{prop}[Logarithmic Poincar\'e inequality on annuli]\label{prop:cor}
There are $\mathsf Q$, $C$, $\vartheta>0$ and $r_*$, depending only on $X$, such that for $0<r<r_*$ and every bounded $f\in C^\infty(A(r/\mathsf Q,\mathsf Q r))$, with $\omega=\osc f$ and $\mathcal E=\mathcal E_{A(r/\mathsf Q,\mathsf Q r)}(f)$,
\[
\inf_{c\in\R}\int_{A(r/2,2r)}|f-c|^2\,\dd\tau\le C\,r^2\log(1/r)\,\mathcal E+C\,\omega^2\,r^{2n+\vartheta}.
\]
\end{prop}

\begin{proof}
We fix $k$ and drop the index. Let $c_0\le1\le C_0$ be the constants of Lemma~\ref{lem:proj}(i). We choose
\[
C_1=2C_0,\qquad0<c_1\le\frac{c_0}4\ \text{ with }\ Kc_1\le\frac{c_0}{16},\qquad K_1\ge4(K+1)C_1,\qquad R_1=K_1r ,
\]
and set
\[
\mathcal U=\{|\zeta|<c_1r,\ \tfrac{c_0r}8<|w|<2R_1\}\cup\{|\zeta|<C_1r,\ R_1<|w|<2R_1\}\subset\C^n .
\]
Let $Z_r$ be the set of $\zeta$ with $c_1r<|\zeta|<C_1r$ and $\zeta\notin\mathcal B_r\cup F$, with $\mathcal B_r$ and $F$ as in Lemmas~\ref{lem:proj} and~\ref{lem:conn}. Its measure is comparable to $r^{2n-2}$. The constant $\mathsf Q$ is chosen so that the subsets of $X$ over $\mathcal U$ and over $\{c_1r\le|\zeta|\le C_1r,\ |w|<2R_1\}$ are relatively compact in $A(r/\mathsf Q,\mathsf Q r)$: it suffices that $\mathsf Q>\max\{4,8C_0/c_0,C_0/c_1,(C_1+2K_1)/c_0\}$. The constants approximating $f$ are chosen in the closed interval between $\inf f$ and $\sup f$.

\emph{Step 1: the unbranched region.} On $\mathcal U$ we have $|w|-K|\zeta|\ge cr$, so $\mathcal U$ has distance at least $cr$ from $D_\pi$. The local inverses of $\pi$ are holomorphic and bounded by $Cr$ on balls of radius $cr$ centered in $\mathcal U$. By the Cauchy estimates, on $\pi^{-1}(\mathcal U)$ the induced metric is comparable to the pull-back of the flat one. The set $r^{-1}\mathcal U$ is a fixed Lipschitz domain that retracts onto a circle. It has only finitely many connected coverings of degree at most $\mu$, up to isomorphism. Hence on each component $\mathcal U_i$ of $\pi^{-1}(\mathcal U)$ there is $c_i$ with
\begin{equation}\label{eq:p1}
\int_{\mathcal U_i}|f-c_i|^2\,\dd\tau_k\le C\,r^2\,\mathcal E .
\end{equation}

\emph{Step 2: the slices.} Let $\zeta\in Z_r$. Since $2K|\zeta|<2R_1\le s_0$ for $r$ small, $\mathcal C_\zeta(2R_1)$ is connected by Lemma~\ref{lem:conn}. The branch values of $w$ have modulus less than $R_1$ and mutual distances at least $cr^M$. By the coarea formula the energy $\mathcal E_\zeta$ of $f$ on $\mathcal C_\zeta(2R_1)$, defined below, is finite for almost every $\zeta\in Z_r$; for such $\zeta$ we apply Proposition~\ref{prop:riv} with $\delta=\min\{1/4,cr^M/R_1\}$, so that $\log(1/\delta)\le C\log(1/r)$. Denoting by $c(\zeta)$ the mean of $f$ with respect to $\dd A$,
\begin{equation}\label{eq:p2}
\int_{\mathcal C_\zeta(2R_1)}|f-c(\zeta)|^2\,\dd A\le C\,r^2\log(1/r)\,\mathcal E_\zeta,\qquad\mathcal E_\zeta=\int_{\mathcal C_\zeta(2R_1)}|\nabla^{\mathcal C_\zeta}f|^2\,\dd\tau_\zeta ,
\end{equation}
where $\dd A$ is the pull-back under $w$ of the Lebesgue measure, while $\tau_\zeta$ and $\nabla^{\mathcal C_\zeta}$ are the area and the gradient of the induced metric; we have used the conformal invariance of the energy. By the area formula, outside the discriminant $\dd\tau_k=\dd A\,\dd^{2n-2}\zeta$, counting sheets, and
\[
c(\zeta)=\frac1{4\pi\mu R_1^2}\int_{|w|<2R_1}\ \sum_{x\in X,\ \pi(x)=(\zeta,w)}f(x)\,\dd^2w ,
\]
so $c(\zeta)$ is measurable in $\zeta$. The Jacobian of $\zeta|_{X^*}$ is bounded, and by the coarea formula $\int_{Z_r}\mathcal E_\zeta\,\dd^{2n-2}\zeta\le C\mathcal E$.

\emph{Step 3: comparison.} Each $\mathcal U_i$ is a covering of $\mathcal U$, so for $\zeta\in Z_r$ the part of $\mathcal C_\zeta(2R_1)\cap\mathcal U_i$ over $\{R_1<|w|<2R_1\}$ has $\dd A$-area at least $3\pi R_1^2$. The product $r^2|c(\zeta)-c_i|^2$ is therefore at most $C$ times the sum of the integrals of $|f-c(\zeta)|^2$ and of $|f-c_i|^2$ over this part. We integrate over $Z_r$, and by \eqref{eq:p1}, \eqref{eq:p2} and Fubini's theorem for $\dd\tau_k=\dd A\,\dd^{2n-2}\zeta$
\[
\int_{Z_r}|c(\zeta)-c_i|^2\,\dd^{2n-2}\zeta\le C\log(1/r)\,\mathcal E,\qquad r^{2n-2}|c_i-c_l|^2\le C\log(1/r)\,\mathcal E .
\]
Let $c^{(k)}=c_i$ for a fixed $i$. The slices have $\dd A$-area at most $Cr^2$ and $\tau_k(\mathcal U_l)\le Cr^{2n}$, so the integral of $|f-c^{(k)}|^2$ with respect to $\tau_k$ over $\mathcal U$ and over $\{\zeta\in Z_r,|w|<2R_1\}$ is at most $Cr^2\log(1/r)\mathcal E$.

A point of $A(r/2,2r)$ has $|\zeta|,|w|\le C_0\rho<C_1r$. If $|\zeta|<c_1r$, then $|\pi|\ge c_0r/2$ gives $|w|>c_0r/4$, and the point lies over $\mathcal U$. If $|\zeta|\ge c_1r$, it lies over $\{\zeta\in Z_r,|w|<2R_1\}$, or over $\mathcal B_r$, or in a set of zero $\tau_k$-measure, over $F$ or over $\{|\zeta|=c_1r\}$. The part over $\mathcal B_r$ has $\tau_k$-measure at most $Cr^2|\mathcal B_r|\le Cr^{2n+\vartheta}$. We obtain
\begin{equation}\label{eq:p3}
\int_{A(r/2,2r)}|f-c^{(k)}|^2\,\dd\tau_k\le C\,r^2\log(1/r)\,\mathcal E+C\,\omega^2r^{2n+\vartheta}.
\end{equation}

\emph{Step 4: summation over the projections.} We fix $\mathsf Q$ larger than the thresholds for $\pi_1,\dots,\pi_{k_0}$ and take the minimum of the radii of validity and the minimum of the values of $\vartheta$: the same annulus $A(r/\mathsf Q,\mathsf Q r)$ contains all the sets used. On $\mathcal G_r$ we have $\tau\le C\tau_k$ for every $k$; by Lemma~\ref{lem:G} and \eqref{eq:p3}, $r^{2n}|c^{(k)}-c^{(1)}|^2$ is at most $C$ times the right-hand side of \eqref{eq:p3}. Since $\tau_k(A(r/2,2r))\le Cr^{2n}$, estimate \eqref{eq:p3} holds with $c^{(1)}$ in place of $c^{(k)}$. Summing over $k$ and using \eqref{eq:plu} we conclude.
\end{proof}

The main result follows from Proposition~\ref{prop:cor} and from the criterion of Section~\ref{sec:crit}.

\begin{teo}\label{teo:A}
Let $X\subset\C^N$ be a complex analytic germ at $0$, of pure dimension $n\ge2$, with an isolated singularity at $0$ and $X^*$ connected near $0$. Every bounded harmonic function on a punctured neighborhood of $0$, for the induced metric, has a limit at $0$. There are $\alpha>0$, depending only on $X$, and, for every small $R_0$, a constant $C$ such that, if $u$ is bounded harmonic on $\Omega_{R_0}$,
\[
|u(p)-u(0)|\le C\,\osc_{\Omega_{R_0}}u\,\bigl(\log(1/\rho(p))\bigr)^{-\alpha}\qquad\text{for }\rho(p)\text{ small}.
\]
\end{teo}

\begin{proof}
We apply Corollary~\ref{cor:log} with $R_0$ in place of $r_0$ and $r_1\le\min\{R_0/(2\mathsf Q),r_*/2,1/2\}$. For $j$ larger than a threshold depending on $r_1$ we have $\log(1/r_j)\le2j$, and Proposition~\ref{prop:cor} gives \eqref{eq:ip} with $\Lambda_j=C_*j$ and $\epsilon_j=C_*r_j^\vartheta$, where $C_*\geq1$ depends only on $X$. In \eqref{eq:vol} one can use the constant $V_0$ of the initial representative. Hence $K$ and $\alpha=\log2/\log K$ depend only on the germ, while the multiplicative constant also depends on $R_0$.
\end{proof}

If $X^*$ has several components, the theorem applies to each branch.

\begin{cor}\label{cor:rami}
Let $X$ be a complex analytic germ of pure dimension $n\ge2$ with an isolated singularity, and let $n_{\rm br}$ be the number of connected components of $X^*$ near $0$. Every bounded harmonic function has a limit at $0$ on each component. The space of germs of bounded harmonic functions, modulo those with a common limit, is isomorphic to $\R^{n_{\rm br}-1}$.
\end{cor}
\begin{proof}
The components of $X^*$, together with $0$, are the irreducible branches of the germ, and Theorem~\ref{teo:A} applies to each of them. The map assigning to a function its $n_{\rm br}$ limits is surjective, because functions that are constant on each component are harmonic. The preimage of the diagonal is the subspace of functions with a common limit (cf.\ \cite[Theorem~A.9]{M3}).
\end{proof}

\begin{oss}[On the exponent]
The exponent $\alpha$ depends on the germ and is not bounded below by a universal constant: on $\{xy=z^{\mathsf k+1}\}$, $\mathsf k\ge2$, the optimal value is $2/(\mathsf k-1)$ (Theorem~\ref{teo:opt}). A H\"older estimate in $\rho$ therefore fails in general. The factor $\log(1/r)$ in Proposition~\ref{prop:cor} is also of the right order: see Remark~\ref{oss:poinc}.
\end{oss}

\section{Bounded functions and positive functions}\label{sec:pos}
In this section $X\subset\R^N$ is a real subanalytic germ of pure dimension $d\ge2$, analytic away from $0$, satisfying the assumptions of \cite{M2} recalled in Section~\ref{sec:prel}, with $\R^N$ in place of $\R^{2N}$: isolated singularity and connected link, hence the Whitney condition at $0$, the product structure and the volume estimate for the links. The complex germs of Section~\ref{sec:prel} are a special case. The notation $\rho$, $\Omega_r$, $L_r$, $A(s,t)$, $\tau$ and Lemma~\ref{lem:max} are used without change. We fix $R$ smaller than the radius $r_0$ of Section~\ref{sec:prel}. On $L_r$ we denote by $\nu$ the unit normal tangent to $X$ and pointing toward $0$. The definitions of Green function and flux in Section~\ref{sec:prel} apply without change.

Lemmas~\ref{lem:dir}--\ref{lem:green} are versions on $\Omega_R$ of classical results of potential theory on regular domains: the Dirichlet problem, the Hopf lemma and the construction of the Green function by exhaustion. We include the proofs because $\Omega_R$ is not a regular domain: in place of the maximum principle on the closed domain we use the zero capacity of the vertex and Lemma~\ref{lem:max}, proved in \cite{M2}. Lemma~\ref{lem:green} also describes the Green function of $\Omega_R$ as the pole tends to the vertex.

\begin{lem}[Dirichlet problem]\label{lem:dir}
For every $b\in C(L_R)$ there is a unique function $h_b$, harmonic and bounded on $\Omega_R$, continuous up to $L_R$, with $h_b=b$ on $L_R$. We have $\|h_b\|_\infty\le\max|b|$, and if $b$ is smooth $h_b$ has finite energy.
\end{lem}
\begin{proof}
On $A(\varepsilon,R)$, which has smooth boundary, the problem is solved classically \cite[Theorem~6.13]{GT}; the adaptation concerns the passage to the limit as $\varepsilon\to0$. Uniqueness follows from Lemma~\ref{lem:max} applied at radii increasing to $R$. Let $b$ be smooth. The solutions on $A(\varepsilon,R)$ with datum $b$ on $L_R$ and $0$ on $L_\varepsilon$ are bounded by $\max|b|$. On each collar $\{r\le\rho\le R\}$, $0<r<R$, the datum on $L_R$ does not depend on $\varepsilon$, and the interior and boundary Schauder estimates \cite[Ch.~6]{GT} give bounds in $C^\ell(\{2r\le\rho\le R\})$, $2r<R$, independent of $\varepsilon$ for every $\ell$. A diagonal subsequence argument, as in the proof of Lemma~\ref{lem:green}(iii), yields a harmonic bounded limit on $\Omega_R$, smooth up to $L_R$ and equal to $b$ on $L_R$; by uniqueness it is $h_b$, and the whole family converges. It has finite energy by \cite[Lemma~2.8]{M2} and by the regularity near $L_R$. For continuous $b$ we choose smooth data $b_i$ converging uniformly to $b$; by Lemma~\ref{lem:max} applied to the differences, $\|h_{b_i}-h_{b_j}\|_\infty\le\max|b_i-b_j|$, so the $h_{b_i}$ converge uniformly to a harmonic function, continuous up to $L_R$ and equal to $b$ on $L_R$, and the bound on $\|h_b\|_\infty$ passes to the limit.
\end{proof}

Let $\mathcal K_R$ be the set of positive harmonic functions on $\Omega_R$, continuous up to $L_R$ and vanishing on $L_R$. For $U\in\mathcal K_R$ we set
\[
\dd\mu_U=\partial_\nu U\,\dd S\ \text{ on }L_R,\qquad F(U)=\mu_U(L_R),
\]
so that $F(U)$ is the flux of Section~\ref{sec:prel}. For $0<r<R$ let $E_r$ be the harmonic function on $A(r,R)$ equal to $1$ on $L_r$ and to $0$ on $L_R$, and let $\Capp_X(r;R)=F(E_r)$ be its flux through $L_R$.

\begin{lem}[Flux measures and capacity]\label{lem:hopf}
\begin{enumerate}[label=(\roman*)]
\item For $U\in\mathcal K_R$, $\mu_U$ is a positive measure on $L_R$ with smooth density, and $F(U)>0$.
\item For $0<r<R$ we have $0<E_r<1$ in $A(r,R)$ and $\Capp_X(r;R)>0$.
\end{enumerate}
\end{lem}
\begin{proof}
These are the versions on $L_R$ of the Hopf lemma and of the strong maximum principle \cite[Lemma~3.4 and Theorem~3.5]{GT}. (i) $U$ is positive in $\Omega_R$, vanishes on $L_R$ and is smooth near $L_R$; the Hopf lemma gives $\partial_\nu U>0$ on $L_R$. (ii) By the strong maximum principle $0<E_r<1$ in $A(r,R)$; the Hopf lemma applied to $E_r$ on $L_R$ gives $\partial_\nu E_r>0$, hence $\Capp_X(r;R)>0$.
\end{proof}

\begin{lem}[Green function]\label{lem:green}
For $y\in\Omega_R$ and $0<\varepsilon<\rho(y)$ let $G_\varepsilon(\cdot,y)=G_{A(\varepsilon,R)}(\cdot,y)$ be the Green function of $A(\varepsilon,R)$ as in Section~\ref{sec:prel}.
\begin{enumerate}[label=(\roman*)]
\item As $\varepsilon\to0$ the functions $G_\varepsilon(\cdot,y)$ increase to a function $G(\cdot,y)$, harmonic away from $y$, vanishing on $L_R$, with $-\Delta G(\cdot,y)=\delta_y$. The convergence holds with all derivatives on compact subsets of $\{0<\rho\le R\}\setminus\{y\}$.
\item $G(\cdot,y)$ has flux $1$ through $L_R$ and, for every $b\in C(L_R)$,
\[
h_b(y)=\int_{L_R}b(x)\,\partial_\nu G(x,y)\,\dd S(x).
\]
\item Every sequence $y_j\to0$ has a subsequence along which $G(\cdot,y_j)$ converges, with all derivatives on compact subsets of $\{0<\rho\le R\}$, to a function $U\in\mathcal K_R$ with $F(U)=1$, and $h_b(y_j)\to\int b\,\dd\mu_U$ for every $b$.
\end{enumerate}
\end{lem}
\begin{proof}
$G_\varepsilon(\cdot,y)$ is the classical Green function of $A(\varepsilon,R)$; the new ingredient is the passage to the limit as $\varepsilon\to0$, which uses the zero capacity of the vertex.

(i) Monotonicity follows from the maximum principle applied to the difference, which is harmonic also at $y$. Green's formula for $G_\varepsilon(\cdot,y)$ and $E_\varepsilon$ shows that the part of the flux leaving through $L_\varepsilon$ is $E_\varepsilon(y)$, hence
\begin{equation}\label{eq:fl}
\int_{L_R}\partial_\nu G_\varepsilon(x,y)\,\dd S(x)=1-E_\varepsilon(y)\le1 .
\end{equation}
Let $\rho(y)<r<R$. On $A(r,R)$ we have $G_\varepsilon(\cdot,y)\ge\min_{L_r}G_\varepsilon(\cdot,y)\,E_r$, with equality on $L_R$; comparing fluxes,
\begin{equation}\label{eq:min}
\min_{L_r}G_\varepsilon(\cdot,y)\le\frac1{\Capp_X(r;R)} .
\end{equation}
Let $B$ be a small closed regular ball centered at $y$ and contained in $\Omega_r$. Some connected compact subset of $\{0<\rho<R\}\setminus\{y\}$ contains $L_r$ and $\partial B$; by the Harnack inequality and \eqref{eq:min}, $G_\varepsilon(\cdot,y)$ is bounded on $L_r\cup\partial B$ by a constant independent of $\varepsilon$, and by the maximum principle it is bounded outside $B$. The interior and boundary elliptic estimates, together with monotonicity, give convergence away from $y$. Near the pole we fix $\varepsilon_0<\min_B\rho$ and set, for $\varepsilon<\varepsilon_0$, $H_\varepsilon=G_\varepsilon(\cdot,y)-G_{\varepsilon_0}(\cdot,y)$. This function is weakly harmonic also at $y$, since the two Dirac masses cancel, hence it is smooth in $B$; it is nonnegative and, by the bounds on $\partial B$ and the maximum principle, uniformly bounded on $B$. By monotonicity and the interior estimates it converges in $B$ to a harmonic function $H$. Hence $G(\cdot,y)=G_{\varepsilon_0}(\cdot,y)+H$ near $y$, and $-\Delta G(\cdot,y)=\delta_y$.

(ii) By comparison, $E_\varepsilon$ decreases as $\varepsilon$ decreases to a bounded harmonic function vanishing on $L_R$, hence to $0$. Passing to the limit in \eqref{eq:fl}, the flux of $G(\cdot,y)$ is $1$. In the Poisson formula for $h_b$ on $A(\varepsilon,R)$ the contribution of $L_\varepsilon$ is at most $\|h_b\|_\infty E_\varepsilon(y)\to0$.

(iii) Let $r_k\downarrow0$ with $r_1<R$. For fixed $k$ and $j$ large we have $\rho(y_j)<r_k/2$.

\emph{Uniform bound.} The convergence in (i) is uniform on $L_{r_k}$, so \eqref{eq:min} passes to the limit as $\varepsilon\to0$ and gives $\min_{L_{r_k}}G(\cdot,y_j)\le1/\Capp_X(r_k;R)$. The function $G(\cdot,y_j)$ is positive harmonic on the connected open set $\{r_k/2<\rho<R\}$, which contains the compact set $L_{r_k}$. By the Harnack inequality \cite[Theorem~8.20 and Corollary~8.21]{GT} there is $C_k$, depending on $r_k$ but not on $j$, such that $\max_{L_{r_k}}G(\cdot,y_j)\le C_k\min_{L_{r_k}}G(\cdot,y_j)$. Hence
\[
0\le G(\cdot,y_j)\le M_k:=\frac{C_k}{\Capp_X(r_k;R)}\quad\text{on }L_{r_k}.
\]
On $A(r_k,R)$ the function $G(\cdot,y_j)$ is harmonic and vanishes on $L_R$; by the maximum principle the same bound holds on all of $A(r_k,R)$. The interior and boundary elliptic estimates then give, for every $\ell$, a bound on $\|G(\cdot,y_j)\|_{C^\ell(\{2r_k\le\rho\le R\})}$ independent of $j$.

\emph{Diagonal subsequence argument.} By the Ascoli--Arzel\`a theorem we extract from the sequence a subsequence converging in $C^1(\{2r_1\le\rho\le R\})$; from this a subsequence converging in $C^2(\{2r_2\le\rho\le R\})$, and so on: at step $k$ the convergence is in $C^k(\{2r_k\le\rho\le R\})$. The diagonal sequence, whose $k$-th term is the $k$-th term of the $k$-th subsequence, is, up to finitely many terms, a subsequence of each of them. It therefore converges in $C^{k'}(\{2r_{k'}\le\rho\le R\})$ for every $k'$, hence in $C^\ell$ on each $\{2r_k\le\rho\le R\}$ for every $\ell$. Since every compact subset of $\{0<\rho\le R\}$ is contained in one of these sets, the convergence holds with all derivatives on compact subsets of $\{0<\rho\le R\}$. Let $U$ be the limit.

\emph{Properties of the limit.} $U$ is harmonic in $\Omega_R$, smooth up to $L_R$, vanishes on $L_R$, and $U\ge0$. The normal derivatives $\partial_\nu G(\cdot,y_j)$ converge uniformly on $L_R$ to $\partial_\nu U$, so by (ii) $F(U)=\lim_jF(G(\cdot,y_j))=1$; in particular $U\not\equiv0$. Since $\Omega_R$ is connected, the strong maximum principle gives $U>0$, that is, $U\in\mathcal K_R$. Finally, by (ii),
\[
h_b(y_j)=\int_{L_R}b\,\partial_\nu G(\cdot,y_j)\,\dd S\longrightarrow\int_{L_R}b\,\partial_\nu U\,\dd S=\int b\,\dd\mu_U .
\]
\end{proof}

The limit values at the vertex of a bounded harmonic function are described by the flux measures of the functions in $\mathcal K_R$ (Theorem~\ref{teo:cl}); this yields the equivalence between the existence of the limit and the Picard principle (Corollary~\ref{cor:eq}) and the decomposition of positive functions (Proposition~\ref{prop:dec}).

For a bounded continuous function $h$ on $\Omega_R$ let $\operatorname{Cl}(h)=\bigcap_{0<r<R}\overline{h(\Omega_r)}$ be the set of limit values of $h$ at $0$. Since $\Omega_r$ is connected, $\operatorname{Cl}(h)$ is a compact interval.

\begin{teo}[Limit values and flux measures]\label{teo:cl}
For every $b\in C(L_R)$
\[
\operatorname{Cl}(h_b)=\Bigl\{\int_{L_R}b\,\dd\mu_U:\ U\in\mathcal K_R,\ F(U)=1\Bigr\}.
\]
\end{teo}
\begin{proof}
If $h_b(y_j)\to\ell$ with $y_j\to0$, Lemma~\ref{lem:green}(iii) gives $U$ with $\ell=\int b\,\dd\mu_U$. It remains to prove the other inclusion. Let $U\in\mathcal K_R$, $F(U)=1$, let $m>0$ be a regular value of $U$ and
\[
\mathcal O_m=\{U<m\},\qquad S_m=\{U=m\},\qquad U_m=\min\{U,m\}.
\]
We show that
\begin{equation}\label{eq:liv}
\int_{L_R}b\,\dd\mu_U=\int_{S_m}h_b\,|\nabla U|\,\dd S,\qquad\int_{S_m}|\nabla U|\,\dd S=1 .
\end{equation}

\emph{Step 1.} For $\psi$ Lipschitz and vanishing near $0$, the divergence formula on $\mathcal O_m$ gives
\begin{equation}\label{eq:div}
\int_{\mathcal O_m}\langle\nabla\psi,\nabla U\rangle\,\dd\tau=-\int_{L_R}\psi\,\dd\mu_U+\int_{S_m}\psi\,|\nabla U|\,\dd S .
\end{equation}
Let $\eta_j$ be the functions of Lemma~\ref{lem:max}, $e_j\to0$ their energies, and
\[
a_j=\int(1-\eta_j)^2|\nabla U_m|^2\,\dd\tau,\qquad M_j=\int_{S_m}(1-\eta_j)^2|\nabla U|\,\dd S .
\]
For $j$ large, $\eta_j$ vanishes near $L_R$. Since $\nabla U_m=\nabla U$ on $\mathcal O_m$ and $\nabla U_m=0$ on $\{U>m\}$, we have $a_j=\int_{\mathcal O_m}(1-\eta_j)^2|\nabla U|^2\,\dd\tau$, and $a_j<\infty$ because $1-\eta_j$ vanishes near $0$. The choice $\psi=(1-\eta_j)^2$, equal to $1$ on $L_R$, in \eqref{eq:div} gives
\[
M_j-1=-2\int_{\mathcal O_m}(1-\eta_j)\langle\nabla\eta_j,\nabla U\rangle\,\dd\tau ,
\]
and by the Cauchy--Schwarz inequality the right-hand side has absolute value at most $2(a_je_j)^{1/2}$. The choice $\psi=(1-\eta_j)^2U_m$, vanishing on $L_R$ and equal to $m(1-\eta_j)^2$ on $S_m$, gives
\[
a_j=mM_j+2\int_{\mathcal O_m}(1-\eta_j)\,U\,\langle\nabla\eta_j,\nabla U\rangle\,\dd\tau\le mM_j+2m(a_je_j)^{1/2},
\]
because $0<U<m$ on $\mathcal O_m$. Substituting the first estimate into the second we get $a_j\le m+4m\,e_j^{1/2}a_j^{1/2}$; with $s=a_j^{1/2}$, the inequality $s^2\le m+4m\,e_j^{1/2}s$ gives $s\le2me_j^{1/2}+(4m^2e_j+m)^{1/2}$. Since $e_j\to0$, we have $\limsup_ja_j\le m$; hence $a_j$ is bounded and $|M_j-1|\le2(a_je_j)^{1/2}\to0$. Since $t_j\to0$, $(1-\eta_j)^2\to1$ pointwise, and Fatou's lemma gives $\int|\nabla U_m|^2\,\dd\tau\le m$ and $\int_{S_m}|\nabla U|\,\dd S\le\liminf_jM_j=1$. With $|\nabla U|\in L^1(S_m)$ as a dominating function, dominated convergence gives $M_j\to\int_{S_m}|\nabla U|\,\dd S$, which is therefore equal to $1$.

\emph{Step 2.} Let $b$ be smooth and $h=h_b$, which has finite energy $\mathcal E(h)$ (Lemma~\ref{lem:dir}). With $\psi=(1-\eta_j)h$ the left-hand side of \eqref{eq:div} is
\[
\int_{\mathcal O_m}(1-\eta_j)\langle\nabla h,\nabla U\rangle\,\dd\tau-\int_{\mathcal O_m}h\,\langle\nabla\eta_j,\nabla U\rangle\,\dd\tau .
\]
As $j\to\infty$ the first integral converges by dominated convergence, since $|\nabla h|\,|\nabla U_m|\in L^1$ by the Cauchy--Schwarz inequality; the second is at most $\|h\|_\infty\,e_j^{1/2}\bigl(\int|\nabla U_m|^2\,\dd\tau\bigr)^{1/2}\to0$. On the right-hand side the term on $S_m$ converges by dominated convergence, with dominating function $\|h\|_\infty|\nabla U|$. We obtain
\[
\int_{\mathcal O_m}\langle\nabla h,\nabla U\rangle\,\dd\tau=-\int_{L_R}b\,\dd\mu_U+\int_{S_m}h\,|\nabla U|\,\dd S .
\]
We show that the left-hand side vanishes. The function $\varphi_j=(1-\eta_j)(U_m-m)$ is Lipschitz, vanishes near $0$ and on $\{U\ge m\}$, and equals $-m$ on $L_R$. Green's formula for $h$ gives
\[
\int_{\Omega_R}\langle\nabla\varphi_j,\nabla h\rangle\,\dd\tau=m\int_{L_R}\partial_\nu h\,\dd S .
\]
The left-hand side is $\int_{\mathcal O_m}(1-\eta_j)\langle\nabla U,\nabla h\rangle\,\dd\tau-\int(U_m-m)\langle\nabla\eta_j,\nabla h\rangle\,\dd\tau$, and the second integral is at most $m\,e_j^{1/2}\mathcal E(h)^{1/2}\to0$; hence $\int_{\mathcal O_m}\langle\nabla h,\nabla U\rangle\,\dd\tau=m\int_{L_R}\partial_\nu h\,\dd S$. With the test function $1-\eta_j$, equal to $1$ on $L_R$, we then have
\[
\Bigl|\int_{L_R}\partial_\nu h\,\dd S\Bigr|=\Bigl|\int\langle\nabla\eta_j,\nabla h\rangle\,\dd\tau\Bigr|\le e_j^{1/2}\mathcal E(h)^{1/2}\to0 :
\]
the flux of $h$ vanishes, and so does the left-hand side. This proves \eqref{eq:liv} for smooth $b$. Now let $b$ be continuous and $b_k$ smooth with $b_k\to b$ uniformly. By Lemma~\ref{lem:dir}, $\|h_{b_k}-h_b\|_\infty\le\max|b_k-b|$, and since the two measures in \eqref{eq:liv} have mass $1$ (Step~1),
\[
\Bigl|\int(b_k-b)\,\dd\mu_U\Bigr|\le\max|b_k-b|,\qquad\Bigl|\int_{S_m}(h_{b_k}-h_b)|\nabla U|\,\dd S\Bigr|\le\max|b_k-b| ;
\]
we can therefore pass to the limit on both sides.

\emph{Step 3.} By \eqref{eq:liv}, $S_m\neq\emptyset$ for every regular value $m$. Since $U$ is bounded on $\{\rho\ge r\}$ for every $r>0$, for $m$ large $S_m\subset\Omega_r$. Hence $\int b\,\dd\mu_U$ belongs to the interval $[\inf_{\Omega_r}h_b,\sup_{\Omega_r}h_b]$ for every $r>0$, that is, to $\operatorname{Cl}(h_b)$.
\end{proof}

\begin{cor}[Limit and Picard principle]\label{cor:eq}
The following are equivalent:
\begin{enumerate}[label=(\alph*)]
\item every bounded harmonic function on a punctured neighborhood of $0$ has a limit at $0$;
\item for every small $R$, $\mathcal K_R=\{tU:\ t>0\}$ for some $U$ (Picard principle).
\end{enumerate}
\end{cor}
\begin{proof}
If (b) holds, by Theorem~\ref{teo:cl} $\operatorname{Cl}(h)$ is a singleton for every bounded harmonic $h$ on $\Omega_R$ continuous up to $L_R$; every bounded harmonic function near $0$ has this property for $R$ small. If (a) holds, two elements $U_1,U_2\in\mathcal K_R$ of flux $1$ satisfy $\int b\,\dd\mu_{U_1}=\int b\,\dd\mu_{U_2}$ for every $b$, hence, since the densities are continuous (Lemma~\ref{lem:hopf}), $\partial_\nu U_1=\partial_\nu U_2$ on $L_R$. The function $w=U_1-U_2$ is harmonic in $\Omega_R$, smooth up to $L_R$, and satisfies $w=0$ and $\partial_\nu w=0$ on $L_R$; since the tangential derivatives also vanish, $\nabla w=0$ on $L_R$. Let $R<R'\le r_0$ and let $W$ be the function on $\Omega_{R'}$ equal to $w$ on $\Omega_R$ and to $0$ on $\{R\le\rho<R'\}$; it is of class $C^1$. For $\varphi\in C^\infty_c(\Omega_{R'})$ Green's formula on $\Omega_R$ gives
\[
\int_{\Omega_{R'}}\langle\nabla W,\nabla\varphi\rangle\,\dd\tau=\int_{\Omega_R}\langle\nabla w,\nabla\varphi\rangle\,\dd\tau=-\int_{L_R}\varphi\,\partial_\nu w\,\dd S=0 ,
\]
that is, $W$ is weakly harmonic in $\Omega_{R'}$. Since $X$ is analytic away from $0$, the induced metric on $X^*$ is real analytic and $W$ is analytic. Since it vanishes on the open set $\{R<\rho<R'\}$ and $\Omega_{R'}$ is connected, $W$ vanishes identically, that is, $U_1=U_2$. Finally $\mathcal K_R\ne\emptyset$ by Lemma~\ref{lem:green}(iii).
\end{proof}

\begin{oss}[Earlier results]\label{oss:nakai}
The equivalence of Corollary~\ref{cor:eq} is known in other settings. For second-order elliptic operators on an end of an orientable manifold with a single ideal boundary component, Nakai \cite{Nakai} proves that the Picard principle for an operator holds if and only if the Riemann theorem holds for the associated operator; for the Laplacian, when the Green function has flux $1$ as in Lemma~\ref{lem:green}(ii), the associated operator is the Laplacian itself. The proof given here is local: it uses the zero capacity of the vertex and requires neither orientability nor the Martin compactification. Theorem~\ref{teo:cl} also has a precedent in \cite{Nakai}: the closed convex hull of the normalized minimal solutions is the whole set of normalized positive solutions \cite[formula~(38)]{Nakai}, bounded solutions are represented by the normal derivative of the kernel on the boundary of the end, that is, by the flux measures \cite[formula~(48)]{Nakai}, and the upper and lower limits of a bounded solution are the maximum and the minimum of its values at the ideal boundary points over the vertex \cite[formula~(50)]{Nakai}. Together with the connectedness of $\Omega_r$, these properties give the description of Theorem~\ref{teo:cl}, of which the proof above is the direct version for germs, obtained from the level sets of the elements of $\mathcal K_R$. For Riemann surfaces, the equivalence between the Picard principle and the existence of the limit, with criteria in terms of moduli of annuli and examples of two-sheeted ends over the punctured disc, is in \cite{Seg}. Under condition (HS) (Definition~\ref{def:HS}) the Picard principle, the existence of the limit and the decomposition of positive functions are in \cite[Proposition~5.16 and Theorem~5.17]{M2}.
\end{oss}

\begin{prop}[Decomposition]\label{prop:dec}
Assume that the conditions of Corollary~\ref{cor:eq} hold, and let $G_R\in\mathcal K_R$ be the generator of flux $1$. If $u$ is positive harmonic on $\Omega_{R'}$ and $0<R<R'$, there are a unique $q\ge0$ and a bounded harmonic function $u_{\rm b}$ with a limit at $0$ such that $u=qG_R+u_{\rm b}$ on $\Omega_R$. The generators for different radii differ by a bounded function.
\end{prop}
\begin{proof}
For $\varepsilon<R$ let $v_\varepsilon$ be harmonic on $A(\varepsilon,R)$, equal to $u$ on $L_\varepsilon$ and to $0$ on $L_R$. By the maximum principle $0\le u-v_\varepsilon\le\max_{L_R}u$, and $v_\varepsilon$ decreases as $\varepsilon$ decreases. The limit belongs to $\mathcal K_R\cup\{0\}$, hence it is $qG_R$, and $u-qG_R$ is bounded. The uniqueness of $q$ follows from the fact that $G_R$ is unbounded, since otherwise it would vanish. For $u=G_{R_0}$, $R<R_0$, we have $q=1$: the flux does not depend on the radius and a bounded harmonic function has zero flux, as in Step~2 of the proof of Theorem~\ref{teo:cl}.
\end{proof}

\section{The Green profile and the multiplicity}\label{sec:prof}
From here to the end of the section $X$ is a complex germ as in Section~\ref{sec:prel}, $d=2n\ge4$. Let $\sigma_{d-1}$ be the volume of the unit sphere of $\R^d$, $\mathsf c_d=1/((d-2)\sigma_{d-1})$ and $\Theta=\operatorname{mult}_0X$. The following lemma restates, in the notation of this paper, the theorems of Lelong and Thie.

\begin{lem}[Density and multiplicity; {\cite[Ch.~III]{Dem}}]\label{lem:dens}
\begin{equation}\label{eq:dens}
\lim_{r\to0}\frac{d\,\tau(\Omega_r)}{\sigma_{d-1}r^d}=\Theta .
\end{equation}
\end{lem}
\begin{proof}
Let $\omega_0=\frac{\mathsf i}2\,\partial\bar\partial|z|^2$ be the standard K\"ahler form of $\C^N$, so that $\omega_0^N/N!$ is the Lebesgue measure. By Lelong's theorem \cite[Ch.~III, Theorem~2.7]{Dem} the current of integration $[X]$ is, in a neighborhood of $0$, a closed positive current of bidimension $(n,n)$. Its trace measure and its Lelong number at $0$ are \cite[Ch.~III, (5.7)]{Dem}
\[
\sigma_{[X]}=[X]\wedge\frac{\omega_0^{\,n}}{n!},\qquad\nu([X],0)=\lim_{r\to0}\frac{\sigma_{[X]}(B(0,r))}{\pi^nr^{2n}/n!} .
\]
By Lemma~\ref{lem:min} the restriction of $\omega_0^n/n!$ to $X^*$ is $\dd\tau$, and since $\{0\}$ has measure zero, $\sigma_{[X]}(B(0,r))=\tau(\Omega_r)$. The volume of the unit ball of $\C^n$ is $\pi^n/n!=\sigma_{2n-1}/(2n)$, hence
\[
\nu([X],0)=\lim_{r\to0}\frac{2n\,\tau(\Omega_r)}{\sigma_{2n-1}\,r^{2n}} .
\]
Thie's theorem \cite[Ch.~III, Theorem~7.7]{Dem} gives $\nu([X],0)=\operatorname{mult}_0X=\Theta$, and with $d=2n$ we obtain \eqref{eq:dens}.
\end{proof}

\begin{teo}[Profile and multiplicity]\label{teo:prof}
For $R$ small, $\mathcal K_R$ consists of the positive multiples of a single function, and its generator $G_R$ of flux $1$ satisfies
\[
G_R\le\frac{\rho^{2-2n}-R^{2-2n}}{(2n-2)\,\sigma_{2n-1}\operatorname{mult}_0X}\quad\text{on }\Omega_R,\qquad
\lim_{r\to0}\max_{L_r}\Bigl|\rho^{2n-2}G_R-\frac1{(2n-2)\,\sigma_{2n-1}\operatorname{mult}_0X}\Bigr|=0 .
\]
\end{teo}
\begin{proof}
The first statement follows from Theorem~\ref{teo:A} and Corollary~\ref{cor:eq}.

\emph{Step 1: comparison function.} Let $W=(\mathsf c_d/\Theta)(\rho^{2-d}-R^{2-d})$. By \eqref{eq:rho2}
\[
-\Delta W=\mathsf e:=\frac{\mathsf c_d}\Theta\,d(d-2)\,\rho^{-d}\bigl(1-|\nabla\rho|^2\bigr)\ge0 .
\]
The divergence formula for $\nabla\rho^2$ on $A(a,r)$ gives $r\int_{L_r}|\nabla\rho|\,\dd S-a\int_{L_a}|\nabla\rho|\,\dd S=d\,\tau(A(a,r))$. By the coarea formula $\int_{L_a}|\nabla\rho|\,\dd S\le\dd\tau(\Omega_a)/\dd a$ and $\tau(\Omega_a)=O(a^d)$, so the term in $a$ tends to zero along a sequence $a\to0$. For a function $\mathsf w$ smooth near $L_r$ we set $F_r(\mathsf w)=\int_{L_r}\partial_\nu\mathsf w\,\dd S$. It follows that
\begin{equation}\label{eq:FW}
F_r(W)=\frac{\mathsf c_d}\Theta(d-2)\,r^{1-d}\int_{L_r}|\nabla\rho|\,\dd S=\frac{d\,\tau(\Omega_r)}{\Theta\,\sigma_{d-1}r^d}\longrightarrow1\qquad(r\to0),
\end{equation}
and that $\int_{\Omega_r}\mathsf e\,\dd\tau=F_r(W)-1<\infty$.

\emph{Step 2: decomposition.} Let $H_\varepsilon$ be harmonic on $A(\varepsilon,R)$ with $H_\varepsilon=W$ on the boundary. Since $W$ is superharmonic and vanishes on $L_R$, $0\le H_\varepsilon\le W$ and $H_\varepsilon$ decreases, as $\varepsilon$ decreases, to a limit $H\in\mathcal K_R\cup\{0\}$. Moreover $W-H_\varepsilon=\int_{A(\varepsilon,R)}G_\varepsilon(\cdot,y)\,\mathsf e(y)\,\dd\tau(y)$. By Lemma~\ref{lem:green}(i) and monotone convergence
\[
W-H=p,\qquad p(x)=\int_{\Omega_R}G(x,y)\,\mathsf e(y)\,\dd\tau(y)\in[0,W(x)].
\]

\emph{Step 3: mean estimate for $p$.} Let $y\in\Omega_R$ and $\mathsf Z_y=\mathsf c_d|x-y|^{2-d}$. By \eqref{eq:rho2}, $\mathsf Z_y$ is superharmonic away from $y$; near $y$, where $X$ is a smooth graph over the tangent plane, $1-|\nabla|x-y||^2=O(|x-y|^2)$ and the mass concentrated at $y$ is $\mathsf c_d(d-2)\sigma_{d-1}=1$. Hence $-\Delta\mathsf Z_y\ge\delta_y$ in the sense of distributions. Comparison on $A(\varepsilon,R)$ gives $G_\varepsilon(\cdot,y)\le\mathsf Z_y$, hence
\begin{equation}\label{eq:Gsup}
G(x,y)\le\mathsf c_d\,|x-y|^{2-d}.
\end{equation}
We decrease $R$ so that the closed ball centered at $0$ of radius $9R$ is contained in the open set where $X$ is defined. The current of integration on $X^*$ is closed and positive, and by the monotonicity of volume ratios \cite[Ch.~III, (5.8)]{Dem} $\tau(X\cap B(y,s))\le Cs^d$ for $s\le6R$, with $C$ independent of $y\in\Omega_R$. If $\rho(y)\le4r$ then $A(r/2,2r)\subset B(y,6r)$, otherwise $|x-y|\ge\rho(y)/2$ on $A(r/2,2r)$. It follows that
\[
\int_{A(r/2,2r)}|x-y|^{2-d}\,\dd\tau(x)\le C\min\{r^2,\ r^d\rho(y)^{2-d}\},
\]
and, by \eqref{eq:Gsup} and Tonelli's theorem,
\begin{equation}\label{eq:p}
r^{-2}\int_{A(r/2,2r)}p\,\dd\tau\le C\int_{\Omega_{4r}}\mathsf e\,\dd\tau+C\int_{\Omega_R\setminus\Omega_{4r}}\Bigl(\frac r{\rho(y)}\Bigr)^{d-2}\mathsf e(y)\,\dd\tau(y)\longrightarrow0\qquad(r\to0),
\end{equation}
by dominated convergence.

\emph{Step 4: the flux of $H$.} Let $\chi\in C^\infty(\R)$, $0\le\chi\le1$, equal to $1$ on $(-\infty,1]$ and to $0$ on $[2,\infty)$, and $\chi_r=\chi(\rho/r)$. Green's formula on $A(r,R)$ gives
\[
-\int_{A(r,2r)}W\Delta\chi_r\,\dd\tau=F_r(W)+\int_{A(r,2r)}\chi_r\,\mathsf e\,\dd\tau,\qquad-\int_{A(r,2r)}H\Delta\chi_r\,\dd\tau=F(H),
\]
with $F(H)=0$ if $H=0$. Since $\Delta\rho=(d-|\nabla\rho|^2)/\rho$, we have $|\Delta\chi_r|\le Cr^{-2}$. By \eqref{eq:FW} and \eqref{eq:p}, $F(H)=1$. Hence $H=G_R$, and $p\ge0$ gives the first estimate.

\emph{Step 5: uniform limit.} Let $0<\delta<1/2$, $p_0\in L_r$ and $\mathsf t=(\mathsf c_d/\Theta)\bigl((1+\delta)^{2-d}-(r/R)^{d-2}\bigr)$. The function $f=(\mathsf t-r^{d-2}G_R)_+$ is subharmonic. On $B(p_0,\delta r)$ we have $\rho\le(1+\delta)r$, hence $r^{d-2}W\ge\mathsf t$ and $f\le r^{d-2}p$. Lemma~\ref{lem:vm} and \eqref{eq:p} give
\[
f(p_0)\le\frac1{\omega_d(\delta r)^d}\int_{A(r/2,2r)}r^{d-2}p\,\dd\tau=\frac{1}{\omega_d\delta^d}\,r^{-2}\int_{A(r/2,2r)}p\,\dd\tau\longrightarrow0
\]
uniformly in $p_0\in L_r$. Hence $\liminf_{r\to0}\min_{L_r}r^{d-2}G_R\ge(\mathsf c_d/\Theta)(1+\delta)^{2-d}$ for every $\delta$, and the upper estimate concludes the proof.
\end{proof}

\begin{cor}[Positive functions]\label{cor:posit}
Let $u$ be a positive harmonic function on a punctured neighborhood of $0$ in $X$. The limit
\[
q=(2n-2)\,\sigma_{2n-1}\operatorname{mult}_0X\,\lim_{x\to0}\rho(x)^{2n-2}u(x)
\]
exists, is finite, and is the coefficient of Proposition~\ref{prop:dec}: $u-qG_R$ is bounded and has a limit at $0$, with the remainder estimate of Theorem~\ref{teo:A}. If $q=0$, $u$ is bounded.
\end{cor}
\begin{proof}
Combine Proposition~\ref{prop:dec} with Theorems~\ref{teo:A} and~\ref{teo:prof}.
\end{proof}

\begin{cor}[Capacity]\label{cor:cap}
$\displaystyle\lim_{r\to0}r^{2-2n}\Capp_X(r;R)=(2n-2)\,\sigma_{2n-1}\operatorname{mult}_0X$.
\end{cor}
\begin{proof}
By the maximum principle $G_R/\max_{L_r}G_R\le E_r\le G_R/\min_{L_r}G_R$ on $A(r,R)$, with equalities on $L_R$. Comparing fluxes, $1/\max_{L_r}G_R\le\Capp_X(r;R)\le1/\min_{L_r}G_R$.
\end{proof}

\begin{oss}[Comparison with known results]
Guo \cite[Theorem~1.12]{Guo} considers a stationary integral varifold in the whole Euclidean space, of dimension at least $3$ and with Euclidean volume growth. The pole $x$ is regular, or it is indecomposable and the singular set of every tangent cone at $x$ has locally finite $\mathcal H^{d-2}$-measure. If $y_i\to x$ is a sequence of regular or indecomposable points along which the rescalings by $|y_i-x|^{-1}$ converge to a cone and the directions $(y_i-x)/|y_i-x|$ converge to an indecomposable point of it, then $|y_i-x|^{d-2}G(x,y_i)$ tends to $\mathsf c_d$ divided by the density at $x$, both for the global and for the Dirichlet Green function. In Theorem~\ref{teo:prof} the assumptions are local, the limit is uniform on the link and there are no assumptions on the tangent cone. Examples covered are $\{xy=z^{m}\}$, $m\ge3$, whose tangent cone is the union of two planes, and $\{x^2+y^3+z^7=0\}$, whose tangent cycle is a plane with multiplicity $2$; in both cases $\operatorname{mult}_0X=2$ and $\rho^2G_R\to1/(8\pi^2)$.

The form of the constant is known in other settings, with a volume density $\Theta$ in place of the multiplicity; note that $d(d-2)\,\omega_d\,\Theta=(d-2)\,\sigma_{d-1}\,\Theta$. For complete manifolds with nonnegative Ricci curvature and Euclidean volume growth, Colding and Minicozzi \cite{CM} proved that the Green function is asymptotic at infinity to that of the cone, with this constant and with $\Theta$ equal to the asymptotic volume ratio; a proof through tangent cones at infinity is given in \cite[Theorem~4.27]{Ding}. For nonparabolic $\mathrm{RCD}(0,N)$ spaces, Honda and Peng \cite[Corollary~3.13]{HP} obtain the limit at the pole with the volume density at the pole. For stationary cones the formula is exact \cite[Lemma~5.4]{Guo}. The comparison of the Dirichlet Green functions on extrinsic balls of a minimal submanifold with those of the model space is in \cite{CLY}, and \cite[Corollary~1.13]{Guo} gives its sharp version for stationary varifolds. Theorem~\ref{teo:prof} has local assumptions, requires no curvature bounds, since only the minimality of the regular part is used, uses the Euclidean distance $\rho$ rather than the intrinsic distance, and gives uniform convergence on the link with no assumption on the tangent cone.
\end{oss}

\section{Smoothings and resolutions}\label{sec:smooth}
We introduce the families of smooth manifolds that approximate the germ away from the vertex (Definition~\ref{def:fam}); Milnor fibers and resolutions are examples (Proposition~\ref{prop:es}). Let $X_0\subset\R^N$ be a germ as in Section~\ref{sec:pos}, with induced metric $g_0$.

\begin{defi}\label{def:fam}
A \emph{desingularizing family} of $X_0$ is a family $(X_\varepsilon,g_\varepsilon,\rho_\varepsilon)$, $0<\varepsilon\le\varepsilon_0$, where $(X_\varepsilon,g_\varepsilon)$ is a smooth compact Riemannian manifold of dimension $d$ each of whose connected components has nonempty boundary, and $\rho_\varepsilon\colon X_\varepsilon\to[0,R]$ is continuous with $\partial X_\varepsilon=\{\rho_\varepsilon=R\}$, for which there are $\delta(\varepsilon)\to0$ and diffeomorphisms
\[
\Psi_\varepsilon\colon X_0\cap\{\delta(\varepsilon)\le\rho\le R\}\longrightarrow\{\rho_\varepsilon\ge\delta(\varepsilon)\},\qquad\rho_\varepsilon\circ\Psi_\varepsilon=\rho,
\]
such that $\Psi_\varepsilon^*g_\varepsilon\to g_0$ in $C^\infty(X_0\cap\{\delta\le\rho\le R\})$ for every $\delta\in(0,R)$.
\end{defi}

\noindent No assumption is made on the geometry of $\{\rho_\varepsilon<\delta(\varepsilon)\}$. Since $\partial X_\varepsilon=\Psi_\varepsilon(L_R)$ is connected and every connected component of $X_\varepsilon$ has nonempty boundary, $X_\varepsilon$ is connected.

\begin{prop}[Examples]\label{prop:es}
The following families are desingularizing, for $R$ small.
\begin{enumerate}[label=(\alph*)]
\item $X_0=\{f=0\}$ and $X_\varepsilon=\{f=\varepsilon\}\cap\{|x|\le R\}$ with the induced metric and $\rho_\varepsilon=|x|$, where $f\colon(\C^{n+1},0)\to(\C,0)$ is holomorphic with an isolated singularity, $n\ge1$, and $X_0^*$ is connected.
\item $X_\varepsilon=\tilde X$, $g_\varepsilon=\pi^*g_0+\varepsilon^2\tilde g$, $\rho_\varepsilon=\rho\circ\pi$, where $\pi^*g_0$ denotes $(\iota\circ\pi)^*g_{\rm eucl}$, with $\iota$ the inclusion of $X_0$ in the ambient space, and $\pi\colon\tilde X\to X_0\cap\{\rho\le R\}$ is a resolution: $\tilde X$ is smooth and compact with boundary $\pi^{-1}(L_R)$, $\pi$ is analytic and surjective and is a diffeomorphism outside $\pi^{-1}(0)$, which has empty interior, and $\tilde g$ is a Riemannian metric on $\tilde X$.
\end{enumerate}
\end{prop}
\noindent For a complex germ with an isolated singularity a resolution as in (b) exists, and it is an isomorphism outside $\pi^{-1}(0)$ \cite{Hir,BM}.
\begin{proof}
(a) On $\{f=0,\ \delta\le|x|\le R\}$ the map $(f,|x|)\colon\C^{n+1}\to\R^2\times\R$ is a submersion, and by compactness it is a submersion on $\{|f|\le\eta_\delta,\ \delta\le|x|\le R\}$ for some $\eta_\delta>0$. For $\varepsilon\le\eta_\delta$ let $V_\varepsilon$ be the vector field of minimal norm such that $\dd f(V_\varepsilon)=\varepsilon$ and $\dd|x|(V_\varepsilon)=0$; it depends smoothly on the point and linearly on $\varepsilon$. Its time-one flow preserves $|x|$, is defined because $f=t\varepsilon$ along the trajectories, maps $\{f=0\}$ to $\{f=\varepsilon\}$ and has the reverse flow as inverse. As $\varepsilon\to0$ it tends to the identity in $C^\infty$. With a sequence $\delta_j\to0$ and thresholds for $\varepsilon$ chosen accordingly, we define a piecewise constant $\delta(\varepsilon)$. The fibers $X_\varepsilon$ are smooth for small $\varepsilon\neq0$. On a compact component without boundary $|x|^2$ would attain a maximum, contradicting \eqref{eq:rho2}.

(b) $\pi^*g_0=(\iota\circ\pi)^*g_{\rm eucl}$ is the pull-back of the Euclidean metric under a smooth map, positive semidefinite, and coincides with the pull-back of $g_0$ outside $\pi^{-1}(0)$; hence $g_\varepsilon$ is a Riemannian metric; we set $\Psi_\varepsilon=\pi^{-1}$. A component of $\tilde X$ without boundary, with $\pi^{-1}(0)$ removed, would have as image an open and closed subset of $X_0\cap\{0<\rho\le R\}$ not meeting $L_R$, hence empty; it would be contained in $\pi^{-1}(0)$, which has empty interior.
\end{proof}

We now compare the solutions of the Dirichlet problem and the Green functions on the manifolds of the family with those on the germ.

Let $b\in C(L_R)$, let $u_0=h_b$ be the bounded solution on $\Omega_R\subset X_0$ with datum $b$, and let $u_\varepsilon$ be the solution of $\Delta_{g_\varepsilon}u_\varepsilon=0$ on $X_\varepsilon$ with datum $b_\varepsilon\in C(\partial X_\varepsilon)$, where $b_\varepsilon\circ\Psi_\varepsilon\to b$ uniformly on $L_R$.

\begin{teo}[Stability]\label{teo:stab}
\begin{enumerate}[label=(\roman*)]
\item $u_\varepsilon\circ\Psi_\varepsilon\to u_0$ uniformly on $\{\delta\le\rho\le R\}$ for every $\delta>0$.
\item $\displaystyle\lim_{\varepsilon\to0}\osc_{\{\rho_\varepsilon\le r\}}u_\varepsilon=\osc_{\Omega_r}u_0$ for every $r\in(0,R)$. In particular $u_0$ has a limit at $0$ if and only if $\displaystyle\lim_{r\to0}\lim_{\varepsilon\to0}\osc_{\{\rho_\varepsilon\le r\}}u_\varepsilon=0$.
\end{enumerate}
\end{teo}
\begin{proof}
(i) By the maximum principle $|u_\varepsilon|\le\max|b_\varepsilon|$. The interior estimates and the convergence of the metrics give, along subsequences, convergence of $u_\varepsilon\circ\Psi_\varepsilon$ in $C^\infty_{\rm loc}(\Omega_R)$ to a bounded harmonic function $v$. If $b$ is smooth and $b_\varepsilon\circ\Psi_\varepsilon=b$, the boundary estimates are uniform near $L_R$: $v$ is continuous up to $L_R$ with value $b$, the convergence is uniform on $\{\delta\le\rho\le R\}$, $v=u_0$ by uniqueness, and the whole family converges. The general case follows by approximating $b$ by smooth functions and applying the maximum principle to the differences.

(ii) Let $\delta(\varepsilon)<r$. Every connected component of $\{\rho_\varepsilon\le r\}$ meets $\{\rho_\varepsilon=r\}$, since otherwise it would be a component of $X_\varepsilon$ without boundary. By the maximum principle $\osc_{\{\rho_\varepsilon\le r\}}u_\varepsilon=\osc_{\{\rho_\varepsilon=r\}}u_\varepsilon$, which by (i) tends to $\osc_{L_r}u_0=\osc_{\Omega_r}u_0$.
\end{proof}

\begin{teo}[Convergence of Green functions]\label{teo:gconv}
Let $p_\varepsilon\in X_\varepsilon$ with $\rho_\varepsilon(p_\varepsilon)\to0$, and let $G_\varepsilon$ be the Green function of $X_\varepsilon$, in the sense of Section~\ref{sec:prel}, with pole $p_\varepsilon$. Every sequence $\varepsilon_j\to0$ has a subsequence along which $G_\varepsilon\circ\Psi_\varepsilon$ converges, with all derivatives on compact subsets of $\{0<\rho\le R\}$, to an element of $\mathcal K_R$ of flux $1$. If $\mathcal K_R$ consists of the positive multiples of a single function, the whole family converges to the generator of flux $1$.
\end{teo}
\begin{proof}
Let $r\in(0,R)$, let $\varepsilon$ be such that $\rho_\varepsilon(p_\varepsilon)<r/2$ and $\delta(\varepsilon)<r/2$, and let $\mathsf m=\min_{\{\rho_\varepsilon=r\}}G_\varepsilon$. By the minimum principle $G_\varepsilon\ge\mathsf m$ on $\{\rho_\varepsilon\le r\}$. The function $\min\{G_\varepsilon,\mathsf m\}$ is constant near the pole, and using it as a test function one finds that its energy is $\mathsf m$. Divided by $\mathsf m$, it is admissible for the capacity $\Capp_\varepsilon(r;R)$ of the condenser between $\{\rho_\varepsilon=r\}$ and $\partial X_\varepsilon$, hence $\mathsf m\le1/\Capp_\varepsilon(r;R)$. This capacity depends only on $\{\rho_\varepsilon\ge r\}$ and converges to $\Capp_{X_0}(r;R)>0$. On $\{\rho_\varepsilon>r/2\}$, $G_\varepsilon$ is positive harmonic; since $L_r$ is connected and the metrics converge, the Harnack inequality holds on $\{\rho_\varepsilon=r\}$ with a constant independent of $\varepsilon$. Hence $G_\varepsilon$ is uniformly bounded on $\{\rho_\varepsilon\ge r\}$. The interior and boundary estimates and a diagonal argument give convergence to a nonnegative harmonic function, vanishing on $L_R$ and of flux $1$, because the flux of $G_\varepsilon$ through $\partial X_\varepsilon$ is $1$.
\end{proof}

\begin{cor}[Complex germs]\label{cor:D}
Let $X$ be a complex germ as in Section~\ref{sec:prel}, $R$ small, and let $(X_\varepsilon)$ be a desingularizing family of $X$, for instance the family of Milnor fibers or the family associated with a resolution. For every choice of poles $p_\varepsilon$ with $\rho_\varepsilon(p_\varepsilon)\to0$ we have $G_\varepsilon\circ\Psi_\varepsilon\to G_R$ with all derivatives on compact subsets of $\{0<\rho\le R\}$, and
\[
\lim_{r\to0}\lim_{\varepsilon\to0}\max_{\{\rho_\varepsilon=r\}}\Bigl|r^{2n-2}G_\varepsilon-\frac1{(2n-2)\,\sigma_{2n-1}\operatorname{mult}_0X}\Bigr|=0 .
\]
In particular the limit does not depend on the poles: it is determined by the germ.
\end{cor}
\begin{proof}
By Theorem~\ref{teo:gconv} every sequence $\varepsilon_j\to0$ has a subsequence along which $G_\varepsilon\circ\Psi_\varepsilon$ converges, with all derivatives on compact subsets of $\{0<\rho\le R\}$, to some $U\in\mathcal K_R$ of flux $1$. By Theorem~\ref{teo:prof}, with $R$ small, $\mathcal K_R$ consists of the positive multiples of a single function, so $U=G_R$; the limit does not depend on the subsequence, and the whole family converges.

Let $\mathsf c=1/((2n-2)\sigma_{2n-1}\operatorname{mult}_0X)$ and $r\in(0,R)$. For $\varepsilon$ small we have $\delta(\varepsilon)\le r$ and $\rho_\varepsilon(p_\varepsilon)<r$. Since $\rho_\varepsilon\circ\Psi_\varepsilon=\rho$ and $\Psi_\varepsilon$ is a diffeomorphism onto $\{\rho_\varepsilon\ge\delta(\varepsilon)\}$, we have $\{\rho_\varepsilon=r\}=\Psi_\varepsilon(L_r)$, and by uniform convergence on the compact set $L_r$
\[
\max_{\{\rho_\varepsilon=r\}}\bigl|r^{2n-2}G_\varepsilon-\mathsf c\bigr|=\max_{L_r}\bigl|r^{2n-2}\,G_\varepsilon\circ\Psi_\varepsilon-\mathsf c\bigr|\longrightarrow\max_{L_r}\bigl|r^{2n-2}G_R-\mathsf c\bigr|\qquad(\varepsilon\to0).
\]
By Theorem~\ref{teo:prof} the right-hand side tends to $0$ as $r\to0$. Without the Picard principle, Theorem~\ref{teo:gconv} only gives limits along subsequences, which may depend on the choice of the poles.
\end{proof}

\begin{oss}[Iterated limit]\label{oss:iter}
By Theorem~\ref{teo:stab}(ii), Theorem~\ref{teo:A} can be reformulated in terms of the smooth approximations: with $u_\varepsilon$ as above and $r$ small,
\[
\lim_{\varepsilon\to0}\osc_{\{\rho_\varepsilon\le r\}}u_\varepsilon\le C\,\osc_{L_R}b\,\bigl(\log(1/r)\bigr)^{-\alpha},
\]
with $\alpha$ as in Theorem~\ref{teo:A} and $C$ depending only on $X$ and $R$. Indeed the limit is $\osc_{\Omega_r}u_0$; by Lemma~\ref{lem:max} and the continuity of $u_0$ up to $L_R$ we have $\osc_{\Omega_R}u_0\le\osc_{L_R}b$, and Theorem~\ref{teo:A} with $R_0=R$ gives $\osc_{\Omega_r}u_0\le2\sup_{\Omega_r}|u_0-u_0(0)|\le2C\osc_{L_R}b\,(\log(1/r))^{-\alpha}$.

In this estimate and in Corollary~\ref{cor:D} the limit in $\varepsilon$ is taken at fixed $r$, and only afterwards is the behavior on the germ as $r\to0$ used. The previous estimate is equivalent to the following: for every small $r$ and every $\eta>0$ there is $\varepsilon(r,\eta)>0$ such that
\[
\osc_{\{\rho_\varepsilon\le r\}}u_\varepsilon\le C\,\osc_{L_R}b\,\bigl(\log(1/r)\bigr)^{-\alpha}+\eta\qquad\text{for }\varepsilon\le\varepsilon(r,\eta),
\]
and, with $\mathsf c=((2n-2)\sigma_{2n-1}\operatorname{mult}_0X)^{-1}$ as in the proof of Corollary~\ref{cor:D}, for every small $r$ and every $\eta>0$
\[
\max_{\{\rho_\varepsilon=r\}}\bigl|r^{2n-2}G_\varepsilon-\mathsf c\bigr|\le\max_{L_r}\bigl|r^{2n-2}G_R-\mathsf c\bigr|+\eta\qquad\text{for }\varepsilon\le\varepsilon(r,\eta),
\]
where the first term on the right tends to $0$ as $r\to0$. The threshold $\varepsilon(r,\eta)$ depends on $r$: we do not claim an estimate valid, with the same constant, for every $\varepsilon\le\varepsilon_0$ and every $r\ge\delta(\varepsilon)$.

A possible route to a uniform estimate is to repeat the proof of Theorem~\ref{teo:A} on $X_\varepsilon$. Every component of $\{\rho_\varepsilon\le r\}$ meets $\{\rho_\varepsilon=r\}$, and by the maximum principle the oscillation on $\{\rho_\varepsilon\le r\}$ equals that on $\{\rho_\varepsilon=r\}$: the geometry of $\{\rho_\varepsilon<\delta(\varepsilon)\}$ plays no role. One needs, however, Proposition~\ref{prop:en} and Proposition~\ref{prop:cor} on the annuli $\{r/\mathsf Q<\rho_\varepsilon<\mathsf Qr\}$, with constants independent of $\varepsilon$ down to scales close to $\delta(\varepsilon)$. Definition~\ref{def:fam} only gives the convergence $\Psi_\varepsilon^*g_\varepsilon\to g_0$ on $\{\delta\le\rho\le R\}$ for fixed $\delta$, with no rate, and does not control these constants. For Milnor fibers (Proposition~\ref{prop:es}(a)) the $X_\varepsilon$ are complex submanifolds of $\C^{n+1}$, hence minimal, and $\Delta|x|^2=2d$ on them. A uniform volume estimate also holds. With $V_\varepsilon(s)=\tau_\varepsilon(\{\rho_\varepsilon<s\})$, for $s$ a regular value of $\rho_\varepsilon$ the divergence formula for $\nabla\rho_\varepsilon^2$ gives $d\,V_\varepsilon(s)=s\int_{\{\rho_\varepsilon=s\}}|\nabla\rho_\varepsilon|\,\dd S$, and by the coarea formula and $|\nabla\rho_\varepsilon|\le1$ we have $s\,V_\varepsilon'(s)\ge d\,V_\varepsilon(s)$. The ratio $s^{-d}V_\varepsilon(s)$ is therefore nondecreasing, and $V_\varepsilon(R)$ is uniformly bounded by the same identity and by the convergence of the metrics near $\partial X_\varepsilon$. It follows that $V_\varepsilon(s)\le Cs^d$ with $C$ independent of $\varepsilon$, and the proof of Proposition~\ref{prop:en} carries over with uniform constants. Proposition~\ref{prop:cor} on the annuli close to the collapsing part remains open. Uniform estimates for Green functions in families of K\"ahler metrics on compact manifolds, with varying complex structure, are in \cite{GTo}; they do not concern the behavior near an isolated singularity considered here.
\end{oss}

\section{Examples}\label{sec:es}
\subsection*{The optimal exponent on the singularities $A_{\mathsf k}$}\addcontentsline{toc}{subsection}{The optimal exponent on the singularities \texorpdfstring{$A_{\mathsf k}$}{Ak}}
As in Section~\ref{sec:prel}, let $m\ge2$ be an integer, $a\in\C\setminus\{0\}$ and $X=A_{\mathsf k}=\{(x,y,z)\in\C^3:\ xy=az^m\}$, with $\mathsf k=m-1$: a linear change of coordinates, in general not unitary, transforms it into $\mathsf X^2+\mathsf Y^2+\mathsf Z^{\mathsf k+1}=0$. The metric depends on the embedding; here we use the one induced in the coordinates $(x,y,z)$. For $m=2$, $X$ is a cone with smooth connected link, and the remainder in the limit at the vertex is a power of $\rho$ \cite[Proposition~5.2]{M2}. We assume $m\ge3$. As observed in Section~\ref{sec:prel}, $X$ is normal of multiplicity $2$, the tangent cone $\{xy=0\}$ is reducible and the surface is not metrically conical for the inner distance \cite{BFN}; for odd $\mathsf k$ the result is in \cite{BF}. In the thick-thin decomposition of \cite{BNP} the surfaces $A_{\mathsf k}$, $\mathsf k\ge2$, have two thick parts and one thin part of rate $(\mathsf k+1)/2$ \cite[Example~15.4]{BNP}: the thick parts correspond to the two lobes and the thin part to the junction, where $|x|\simeq|y|\simeq\rho^{(\mathsf k+1)/2}$.

A homothety of ratio $\lambda>0$ transforms $\{xy=az^m\}$ into $\{xy=\lambda^{2-m}az^m\}$, and homotheties preserve harmonic functions; after a rotation of the coordinate $z$ we may therefore assume $a=1$. We set
\[
X_+=X\cap\{|x|\ge|y|\},\quad X_-=X\cap\{|y|\ge|x|\},\quad\tau_\rho=\log(1/\rho),\quad\delta(z)=|z|^{m/2}.
\]
The connected group $\mathbb G=\{(\xi,\eta,\zeta)\in(S^1)^3:\xi\eta=\zeta^m\}$ and the swap $\sigma_{xy}(x,y,z)=(y,x,z)$ act on $X$ by isometries.

We first establish the following auxiliary results: a comparison principle at the vertex (Lemma~\ref{lem:conf}), a Poincar\'e inequality on the lobes (Lemma~\ref{lem:lobi}), the estimate for functions whose mean on the orbits of $\mathbb G$ is zero or which are invariant under both $\mathbb G$ and the swap (Lemma~\ref{lem:resto}), the gradients and Laplacians of functions of $\log|x|$ and $\log|y|$ (Lemmas~\ref{lem:grad} and~\ref{lem:lap}), and the barriers (Proposition~\ref{prop:bar}). The optimal exponent (Theorem~\ref{teo:opt}) and the asymptotic coefficient (Theorem~\ref{teo:coeff}) follow.

\begin{lem}[Comparison at the vertex]\label{lem:conf}
Let $\mathcal O\subset\Omega_R$ be open and let $h$ be bounded, continuous on $\overline{\mathcal O}\cap\{0<\rho\le R\}$, weakly subharmonic in $\mathcal O$ and nonpositive on $\partial\mathcal O\cap\{0<\rho\le R\}$. Then $h\le0$.
\end{lem}
\begin{proof}
By \eqref{eq:rho2}, $\rho^{-2}$ is superharmonic, positive and diverges at the vertex. For $\eta>0$ the function $h-\eta\rho^{-2}$ is subharmonic and negative on $\mathcal O\cap L_\varepsilon$ for $\varepsilon$ small. The weak maximum principle on $\mathcal O\cap A(\varepsilon,R)$ gives $h\le\eta\rho^{-2}$, and we let $\eta$ tend to zero.
\end{proof}

\begin{lem}[Poincar\'e inequality on the lobes]\label{lem:lobi}
There are $C$ and $r_*$ such that, for $0<r<r_*$ and $f\in C^\infty(A(r/16,16r))$,
\[
\int_{X_\pm\cap A(r/2,2r)}|f-c_\pm|^2\,\dd\tau\le C\,r^2\int_{A(r/16,16r)}|\nabla f|^2\,\dd\tau ,
\]
where $c_+$ and $c_-$ are the means of $f$ on $X_+\cap\{r/4<(|x|^2+|z|^2)^{1/2}<4r\}$ and on $X_-\cap\{r/4<(|y|^2+|z|^2)^{1/2}<4r\}$.
\end{lem}
\begin{proof}
Let $r$ be such that $2\delta(z)\le|z|$ for $|z|\le4r$. $X_+\setminus\{0\}$ is the graph of $y=z^m/x$ over $\{|x|\ge\delta(z)\}\setminus\{0\}$. From
\[
\dd y=-\frac yx\,\dd x+m\,\frac yz\,\dd z\qquad\text{and}\qquad|y|^2\le|xy|=|z|^m
\]
it follows that the induced metric is comparable to the flat metric of $\C^2$; moreover $\rho_+=(|x|^2+|z|^2)^{1/2}$ satisfies $\rho_+\le\rho\le\sqrt2\,\rho_+$.

We extend $f$ to $\{|x|<\delta(z)\}$. Let $I_z(x)=\delta(z)^2x/|x|^2$, $\eta=\eta_0(|x|/\delta(z))$ with $\eta_0$ smooth, vanishing on $[0,1/2]$ and equal to $1$ on $[3/4,\infty)$, and
\[
\tilde f(x,z)=\eta\,f(I_z(x),z)+(1-\eta)\,\mathsf a(z),\qquad\mathsf a(z)=\frac1{3\pi}\int_{1<|\xi'|<2}f(\delta(z)\xi',z)\,\dd^2\xi'.
\]
For $\delta/2<|x|<\delta$ we have $\delta<|I_z(x)|<2\delta$; the derivatives of $I_z$ with respect to $x$ and the Jacobian of the inverse are bounded, and $|\partial_zI_z|\le4|\nabla\delta|\le C$. Moreover $|\nabla_x\eta|\le C/\delta$ and $|\nabla_z\eta|\le C|\nabla\delta|/\delta$. The Poincar\'e inequality on the annulus $\{\delta<|\xi|<2\delta\}$ controls the terms containing derivatives of $\eta$, and differentiating under the integral sign controls $\nabla\mathsf a$. For every $z\ne0$
\[
\int_{|x|<\delta(z)}|\nabla\tilde f|^2\,\dd^2x\le C\int_{\delta(z)<|\xi|<2\delta(z)}|\nabla f(\xi,z)|^2\,\dd^2\xi .
\]
If $(x,z)$ satisfies $r/4<\rho_+<4r$ and $|x|<\delta(z)$, then $r/5<|z|<4r$, and the points $(\xi,z)$ used in the extension have $|\xi|\le|z|$, hence $r/5<\rho<7r$. We obtain a function on $\{r/4<\rho_+<4r\}\subset\C^2$ whose energy is controlled by that of $f$ on $A(r/16,16r)$, and we apply the Poincar\'e inequality on this annulus, with constant $Cr^2$. The constant so obtained can be replaced by the mean of $f$ on $X_+\cap\{r/4<\rho_+<4r\}$. For $X_-$ we use $\sigma_{xy}$.
\end{proof}

\begin{lem}[Remainder]\label{lem:resto}
Let $f$ be bounded harmonic on $\Omega_R$. Assume that the mean of $f$ on the orbits of $\mathbb G$ vanishes, or that $f$ is invariant under $\mathbb G$ and $\sigma_{xy}$. Then $|f(p)-f(0)|\le C\osc_{\Omega_R}f\,\rho(p)^{\alpha'}$, with $\alpha'>0$ and $C$ independent of $f$.
\end{lem}
\begin{proof}
The sets defining $c_\pm$ are invariant under $\mathbb G$ and exchanged by $\sigma_{xy}$. In the first case $c_+=c_-=0$, in the second $c_+=c_-$. Hence \eqref{eq:ip} holds for $u=f$ with $\mathsf Q=16$, $\Lambda_j=C$, $\epsilon_j=0$. With $W_j=\osc_{\Omega_{r_j}}f$, Theorem~\ref{teo:crit} gives $(J'-J)\,W_{J'}^2\le C\,W_{J-5}^2$. For $J'-J$ equal to a fixed, sufficiently large integer, $W_{J'}\le W_{J-5}/2$, and iteration gives the claim.
\end{proof}

\paragraph{Functions of $\log|x|$ and $\log|y|$.} On $\{xyz\ne0\}$ let $\lambda_1=\log|x|$, $\lambda_2=\log|y|$ and
\[
S=\lambda_1+\lambda_2=m\log|z|,\qquad D=\lambda_1-\lambda_2 ,
\]
which are harmonic on $X$, being locally real parts of holomorphic functions. On $X_+$ let $\mathsf W=1+|y/x|^2+m^2|y/z|^2$; near $0$ we have $1\le\mathsf W\le C$.

\begin{lem}\label{lem:grad}
On $X_+\cap\{z\ne0\}$, in the induced metric,
\[
|\nabla S|^2=\frac{m^2}{|z|^2}\,\frac{1+|y/x|^2}{\mathsf W},\qquad
\langle\nabla S,\nabla D\rangle=-\frac{m^2}{|z|^2}\,\frac{1-|y/x|^2}{\mathsf W},\qquad
|\nabla\lambda_1|^2\le\frac1{|x|^2}.
\]
\end{lem}
\begin{proof}
In the coordinates $(x,z)$ the Hermitian matrix of the metric is $I+b^*b$, with $b=(-y/x,\,my/z)$ a row vector, and its inverse is $I-b^*b/\mathsf W$. The squared norms of $\dd x/x$, of $\dd y/y=b/y$ and of $\dd z/z$ are
\[
\frac{1+m^2|y/z|^2}{|x|^2\,\mathsf W},\qquad\frac{|x|^{-2}+m^2|z|^{-2}}{\mathsf W},\qquad\frac{1+|y/x|^2}{|z|^2\,\mathsf W},
\]
and $|\nabla\log|f||=|\dd f/f|$ for $f$ holomorphic. We use $S=m\log|z|$ and $\langle\nabla S,\nabla D\rangle=|\nabla\lambda_1|^2-|\nabla\lambda_2|^2$.
\end{proof}

\noindent For $\gamma>0$ let, on $X_+\cap\{z\neq0\}$ near $0$,
\[
g_\gamma=\frac{m^{\gamma+1}}{m-2}\,D\,(-S)^{-\gamma-1}.
\]
We write $\mathsf T=\log(1/|z|)$ and $|x|=e^s|z|$. Then $-S=m\mathsf T$, $D=(m-2)\mathsf T+2s$ and
\begin{equation}\label{eq:gg}
g_\gamma=\mathsf T^{-\gamma}+\beta\,s\,\mathsf T^{-\gamma-1}.
\end{equation}

\begin{lem}\label{lem:lap}
On $X_+\cap\{z\neq0\}$
\[
\Delta g_\gamma=\frac{(\gamma+1)\,m^{\gamma+3}}{(m-2)\,|z|^2\,\mathsf W}(-S)^{-\gamma-2}\Bigl[(\gamma+2)\frac D{-S}\bigl(1+e^{-2D}\bigr)-2\bigl(1-e^{-2D}\bigr)\Bigr].
\]
There are $C,c>0$, depending on $\gamma$ and $m$, such that on $X_+\cap\{0<|x|\le e|z|\}$, for $|z|$ small,
\[
|\Delta g_\gamma|\le C\min\{1,D\}\,\frac{\mathsf T^{-\gamma-2}}{|z|^2},\qquad\Delta g_\beta\le-c\min\{1,D\}\,\frac{\mathsf T^{-\beta-2}}{|z|^2}.
\]
\end{lem}
\begin{proof}
For $F=F(S,D)$ we have $\Delta F=F_{SS}|\nabla S|^2+2F_{SD}\langle\nabla S,\nabla D\rangle+F_{DD}|\nabla D|^2$, and $|y/x|=e^{-D}$: the formula follows from Lemma~\ref{lem:grad}. On $\{|x|\le e|z|\}$ we have $0\le D\le(m-2)\mathsf T+2$, hence
\[
\frac D{-S}\le\frac{m-2}m+\frac C{\mathsf T},\qquad\frac D{-S}\le C\min\{1,D\},\qquad1-e^{-2D}\le2\min\{1,D\}.
\]
The first estimate follows. Let $\gamma=\beta$. For a fixed $D_0>0$ and $D\le D_0$, the bracket is at most $CD/\mathsf T-c\min\{1,D\}$. For $D\ge D_0$ it is at most
\[
(\beta+2)\frac{m-2}m\bigl(1+e^{-2D_0}\bigr)-2\bigl(1-e^{-2D_0}\bigr)+\frac C{\mathsf T},\qquad\text{with}\quad(\beta+2)\frac{m-2}m-2=-\frac2m ,
\]
and it is less than $-1/m$ if $D_0$ and $\mathsf T$ are large.
\end{proof}

\begin{prop}[Barriers]\label{prop:bar}
For $R$ small there are on $X_+\cap\Omega_R$ two locally Lipschitz bounded functions $v$, $V$, depending only on $|x|$, $|y|$, $|z|$, with the following properties.
\begin{enumerate}[label=(\roman*)]
\item $v$ is subharmonic and positive in the interior of $X_+$, vanishes on $\{|x|=|y|\}$, and $v\ge c\,\tau_\rho^{-\beta}$ on $\{|x|\ge|z|\}$.
\item $V$ is superharmonic and positive in the interior of $X_+$, vanishes on $\{|x|=|y|\}$, $V\ge c(\varepsilon)\min\{1,D\}$ on $X_+\cap A(\varepsilon,R)$ for every $\varepsilon>0$, and $V\le C\,\tau_\rho^{-\beta}$.
\item With $\mathsf P=\min\{1,|D|/((m-2)\tau_\rho)\}$, and $\mathsf P=1$ where $z=0$, on $X_+\setminus\{|x|=|y|\}$
\[
\Bigl|\frac{\tau_\rho^\beta v}{\mathsf P}-1\Bigr|+\Bigl|\frac{\tau_\rho^\beta V}{\mathsf P}-1\Bigr|\le C\,\tau_\rho^{-1/2}\qquad\text{near }0 .
\]
\end{enumerate}
\end{prop}
\begin{proof}
Where $z=0$ we set $\min\{1,D\}=1$; the extension is continuous on $X_+\setminus\{0\}$. The functions are constructed on a radius larger than $R$, so that their traces on $L_R$ are defined.

Let $\ell=-\lambda_1=\log(1/|x|)$. For $|x|=e^s|z|$ and $|s|\le1$
\begin{equation}\label{eq:l}
\ell^{-\gamma}=\mathsf T^{-\gamma}+\gamma\,s\,\mathsf T^{-\gamma-1}+O(\mathsf T^{-\gamma-2}).
\end{equation}
For $\gamma=\beta$ the first two terms of \eqref{eq:gg} and \eqref{eq:l} coincide; for $\gamma=\beta+1/2$ we have $\ell^{-\gamma}-g_\gamma=(s/2)\,\mathsf T^{-\beta-3/2}+O(\mathsf T^{-\beta-5/2})$.

(i) Let $v_1=\ell^{-\beta}+\ell^{-\beta-1/2}$ and
\[
v_0=g_\beta+g_{\beta+1/2}+A\,(-S)^{-\beta-2}\Bigl(\frac{|x|^2}{|z|^2}-|z|^{m-2}\Bigr).
\]
The function $v_1$ is subharmonic, because $\ell$ is harmonic and $t\mapsto t^{-\gamma}$ is convex. On $\{|x|\le e|z|\}$ the function $x/z$ is holomorphic and, by the form of the metric, $\Delta(|x/z|^2)\ge c|z|^{-2}$ and $|\nabla(|x/z|^2)|\le C|z|^{-1}$, with constants independent of $A$. The terms containing derivatives of $(-S)^{-\beta-2}$ are $O(A\mathsf T^{-\beta-3}|z|^{-2})$, those containing $|z|^{m-2}$ are $O(A|z|^{m-4}\mathsf T^{-\beta-2})$. By Lemma~\ref{lem:lap}, $\Delta(g_\beta+g_{\beta+1/2})\ge-C\mathsf T^{-\beta-2}|z|^{-2}$. We fix $A$ large, then $R$ small: $v_0$ is subharmonic on $\{|x|\le e|z|\}$. For $|s|\le1$
\[
v_1-v_0=\tfrac12\,s\,\mathsf T^{-\beta-3/2}+O(\mathsf T^{-\beta-2}),
\]
hence $v_0>v_1$ for $s=-1$ and $v_1>v_0$ for $s=1$. We define
\[
v=\begin{cases}v_0&\text{where }|x|\le e^{-1}|z|,\\ \max\{v_0,v_1\}&\text{where }e^{-1}|z|\le|x|\le e|z|,\\ v_1&\text{where }|x|\ge e|z|.\end{cases}
\]
Near $s=\pm1$ the definitions agree, and $v$ is locally the maximum of subharmonic functions. From $|xy|=|z|^m$ it follows that $|x|^2=e^D|z|^m$, hence
\begin{equation}\label{eq:Q}
0\le\frac{|x|^2}{|z|^2}-|z|^{m-2}=\frac{|x|^2}{|z|^2}\bigl(1-e^{-D}\bigr)\le e^2\min\{1,D\}\qquad\text{if }|x|\le e|z| .
\end{equation}
Therefore $v_0>0$ for $D>0$ and $v_0=0$ for $D=0$. Finally $v\ge v_1\ge\ell^{-\beta}$ for $|x|\ge|z|$, where $\ell\le\tau_\rho+C$.

(ii) Let
\[
V_1=\ell^{-\beta}-\ell^{-\beta-1/2}-A\,\tau_\rho^{-\beta-1},\qquad V_0=g_\beta-g_{\beta+1/2}-A\,g_{\beta+1}.
\]
In real dimension $4$ we have $\Delta\log\rho=(4-2|\nabla\rho|^2)/\rho^2\ge2/\rho^2$, hence $\Delta(\tau_\rho^{-\beta-1})\ge2(\beta+1)\tau_\rho^{-\beta-2}\rho^{-2}$. On $\{|x|\ge e^{-1}|z|\}$ we have $\rho\le C|x|$ and $\Delta(\ell^{-\beta})=\beta(\beta+1)\ell^{-\beta-2}|\nabla\lambda_1|^2\le C\tau_\rho^{-\beta-2}\rho^{-2}$: for $A$ large, $V_1$ is superharmonic in this region, near $0$. With $A$ fixed, by Lemma~\ref{lem:lap}
\[
\Delta V_0\le\min\{1,D\}\,|z|^{-2}\bigl(-c\,\mathsf T^{-\beta-2}+C\,\mathsf T^{-\beta-5/2}+CA\,\mathsf T^{-\beta-3}\bigr)\le0
\]
on $\{|x|\le e|z|\}$ for $|z|$ small. For $|s|\le1$ we have $\tau_\rho=\mathsf T+O(1)$, the terms with $A$ differ by $O(\mathsf T^{-\beta-2})$, and
\[
V_1-V_0=-\tfrac12\,s\,\mathsf T^{-\beta-3/2}+O(\mathsf T^{-\beta-2}).
\]
We set $V=V_0$ for $|x|\le e^{-1}|z|$, $V=\min\{V_0,V_1\}$ in the intermediate region and $V=V_1$ for $|x|\ge e|z|$; then $V$ is locally the minimum of superharmonic functions. The other statements follow from $V_0=g_\beta(1+O(\mathsf T^{-1/2}))$, $V_1=\ell^{-\beta}(1+O(\ell^{-1/2}))$, $D\le C\mathsf T$ and $\tau_\rho=\mathsf T+O(1)$ where $|x|\le e|z|$, and from $\ell=\tau_\rho+O(1)$ where $|x|\ge e^{-1}|z|$.

(iii) Where $|x|\le e|z|$ we have $g_\beta=D\,\mathsf T^{-\beta-1}/(m-2)$, and by \eqref{eq:Q} the term with $A$ in $v_0$ is $O(\mathsf T^{-1})g_\beta$. Hence $v_0$ and $V_0$ are of the form $g_\beta(1+O(\mathsf T^{-1/2}))$, uniformly up to $D=0$. Since $\mathsf T=\tau_\rho+O(1)$ and $D\le(m-2)\tau_\rho+C$, we have $\tau_\rho^\beta g_\beta=\mathsf P\,(1+O(\tau_\rho^{-1}))$. Where $|x|\ge e^{-1}|z|$ we have $D\ge(m-2)\tau_\rho-C$, hence $\mathsf P=1+O(\tau_\rho^{-1})$, and $v_1$ and $V_1$ are of the form $\tau_\rho^{-\beta}(1+O(\tau_\rho^{-1/2}))$.
\end{proof}

\begin{teo}\label{teo:opt}
Let $m\ge3$ and $\beta=\dfrac2{m-2}=\dfrac2{\mathsf k-1}$.
\begin{enumerate}[label=(\roman*)]
\item For every small $R$ there is $C$ such that every bounded harmonic function $u$ on $\Omega_R$ satisfies
\[
|u(p)-u(0)|\le C\,\osc_{\Omega_R}u\,\bigl(\log(1/\rho(p))\bigr)^{-\beta}\qquad\text{for }\rho(p)\le R/2 .
\]
\item There are $R>0$, $c>0$ and a bounded harmonic function $u$ on $\Omega_R$, with $u(0)=0$, such that $u\ge c\,(\log(1/\rho))^{-\beta}$ on $\{|x|\ge|z|,\ |x|\ge|y|\}$ near $0$.
\end{enumerate}
\end{teo}

\noindent Theorem~\ref{teo:coeff} refines (i): the quantity $(\log(1/\rho))^\beta(u-u(0))$ tends uniformly to a constant $\mathsf c(u)$ on $\{|x|\ge\max\{|y|,\epsilon\rho\}\}$ for every fixed $\epsilon>0$, and to $-\mathsf c(u)$ on the symmetric region; the profile in the junction between the two lobes is explicit. In Theorem~\ref{teo:A} the logarithmic estimate therefore cannot be replaced by a H\"older estimate, and the exponent is not bounded below by a universal constant, not even for normal surfaces of multiplicity $2$.

\begin{proof}[Proof of Theorem~\ref{teo:opt}]
(i) The limit $u(0)$ exists by Theorem~\ref{teo:A}. Let $\bar u$ be the mean of $u$ on the orbits of $\mathbb G$, and let
\[
u_{\rm p}=\tfrac12\bigl(\bar u+\bar u\circ\sigma_{xy}\bigr),\qquad u_{\rm d}=\tfrac12\bigl(\bar u-\bar u\circ\sigma_{xy}\bigr).
\]
These functions are harmonic, and Lemma~\ref{lem:resto} applies to $u-\bar u$ and $u_{\rm p}$. Where $xyz\ne0$ the function $u_{\rm d}$ depends only on $|x|$ and $|y|$, because $\mathbb G$ acts transitively on the triples of arguments compatible with the equation; being antisymmetric, it vanishes on $\{|x|=|y|\}$, and $u_{\rm d}(0)=0$.

Let $R'<R$ be a radius for which Proposition~\ref{prop:bar} holds. Near $L_{R'}$ the function $u_{\rm d}$ has derivatives bounded by $C\osc_{\Omega_R}u$ and vanishes on $\{D=0\}$, where $\dd D\ne0$. Hence $|u_{\rm d}|\le C\osc_{\Omega_R}u\,\min\{1,D\}\le\mathsf K V$ on $L_{R'}\cap X_+$, with $\mathsf K=C\osc_{\Omega_R}u$. Lemma~\ref{lem:conf}, applied to $u_{\rm d}-\mathsf KV$ in the interior of $X_+\cap\Omega_{R'}$, gives $u_{\rm d}\le\mathsf KV\le C\osc_{\Omega_R}u\,\tau_\rho^{-\beta}$ on $X_+\cap\Omega_{R'}$; the same holds for $-u_{\rm d}$ and, via $\sigma_{xy}$, on $X_-$. For $R'\le\rho\le R/2$ the estimate is trivial.

(ii) Let $b$ be the continuous function on $L_R$ equal to $v$ on $L_R\cap X_+$ and to $-v\circ\sigma_{xy}$ on $L_R\cap X_-$. The bounded solution $u=h_b$ (Section~\ref{sec:pos}) is invariant under $\mathbb G$ and antisymmetric, hence vanishes on $\{|x|=|y|\}$ and at the vertex. By Lemma~\ref{lem:conf}, applied to $v-u$, we have $u\ge v$ on $X_+$.
\end{proof}

\begin{teo}[Coefficient]\label{teo:coeff}
Let $m\ge3$. For every bounded harmonic function $u$ on $\Omega_R$ there is $\mathsf c(u)\in\R$ such that, as $\rho(p)\to0$,
\[
u(p)=u(0)+\mathsf c(u)\,\operatorname{sgn}(D)\,\mathsf P(p)\,\tau_\rho^{-\beta}+o(\tau_\rho^{-\beta})
\]
uniformly in $p$, with $\mathsf P$ as in Proposition~\ref{prop:bar}(iii) and $\operatorname{sgn}(D)=\pm1$ in the interior of $X_\pm$. The linear functional $u\mapsto\mathsf c(u)$ is not zero and satisfies $|\mathsf c(u)|\le C\osc_{\Omega_R}u$.
\end{teo}
\begin{proof}
By Lemma~\ref{lem:resto} it suffices to consider $u_{\rm d}$, and by antisymmetry it suffices to consider $X_+$. We show that there is $\mathsf c$ with
\begin{equation}\label{eq:coeff}
\lim_{r\to0}\ \sup_{L_r\cap X_+,\,D>0}\Bigl|\frac{\tau_\rho^\beta u_{\rm d}}{\mathsf P}-\mathsf c\Bigr|=0 .
\end{equation}
From the proof of Theorem~\ref{teo:opt}(i) we have $|u_{\rm d}|\le\mathsf KV$ on $X_+\cap\Omega_{R'}$. Let $r_i\to0$ and $t_i=\log(1/r_i)$.

\emph{Step 1: rescaling of the lobe.} Let $U_i(x,z)$ be $t_i^\beta$ times the value of $u_{\rm d}$ at the point of $X_+$ with coordinates $(r_ix,r_iz)$. On compact subsets of $\{x\ne0\}\subset\C^2$ the rescaled lobes are graphs of $r_i^{m-2}z^m/x$, which converges to $0$ with all derivatives, and $|U_i|\le\mathsf K\,C$ with $C$ independent of the compact set, for $i$ large. Along a subsequence $U_i$ converges locally uniformly to a bounded harmonic function on $\C^2\setminus\{x=0\}$. The set $\{x=0\}$ has zero local capacity: the cutoff $\eta_\delta$ in the variable $|x|$, vanishing for $|x|\le\delta^2$, equal to $1$ for $|x|\ge\delta$ and equal to $\log(|x|/\delta^2)/\log(1/\delta)$ between the two radii, has energy $O(1/\log(1/\delta))$ on every compact set. By the Caccioppoli inequality, with test functions $\varphi^2\eta_\delta^2$, the limit function has locally finite energy up to $\{x=0\}$; in the weak formulation with test functions $\varphi\eta_\delta$ the terms containing $\nabla\eta_\delta$ tend to zero by the Cauchy--Schwarz inequality and boundedness. The function therefore extends to a bounded weakly harmonic function on $\C^2$, which is a constant $\mathsf c$ by Liouville's theorem.

\emph{Step 2: the junction.} We write $r$, $t$ for $r_i$, $t_i$. Let $0<\epsilon_0<1/4$ with $\epsilon_0\leq e^{-1}/2$, and
\[
\mathcal N=X_+\cap\{\tfrac r2<|z|<2r,\ \delta(z)<|x|<\epsilon_0r\},\qquad F=\frac D{(m-2)t}.
\]
$F$ is harmonic, positive in $\mathcal N$ and vanishes on $\{D=0\}$. By Proposition~\ref{prop:bar}(iii), $|t^\beta u_{\rm d}|\le CF$ on $\overline{\mathcal N}$, with $C$ independent of $\epsilon_0$ and $r$. On $\{|x|=\epsilon_0r\}$ we have $F=1+O_{\epsilon_0}(1/t)$ and, by Step~1, $|t^\beta u_{\rm d}-\mathsf cF|\le\theta_iF$, with $\theta_i\to0$ for fixed $\epsilon_0$. Let
\[
\mathsf b=\Bigl(\frac{|z|^2}{r^2}-1\Bigr)^2+M\Bigl(\epsilon_0^2-\frac{|x|^2}{r^2}\Bigr)\ge0\quad\text{on }\overline{\mathcal N}.
\]
By Lemma~\ref{lem:grad}
\[
\langle\nabla|z|^2,\nabla D\rangle=\frac{2|z|^2}m\langle\nabla S,\nabla D\rangle=-\frac{2m(1-e^{-2D})}{\mathsf W},
\]
hence $\Delta\bigl((|z|^2/r^2-1)^2D\bigr)\le C_2D/r^2$. On the other hand $\Delta|x|^2\ge4/\mathsf W$ and
\[
\langle\nabla|x|^2,\nabla D\rangle=2|x|^2\bigl(|\nabla\lambda_1|^2-\langle\nabla\lambda_1,\nabla\lambda_2\rangle\bigr)\ge0,\qquad\text{because}\quad\langle\nabla\lambda_1,\nabla\lambda_2\rangle=-\frac1{|x|^2\mathsf W};
\]
hence $\Delta(|x|^2D)\ge c_2D$. For $M>C_2/c_2$, independent of $r$ and $\epsilon_0$, the function $\mathsf bF$ is superharmonic in $\mathcal N$. On the faces $|z|=r/2$ and $|z|=2r$ we have $\mathsf b\ge9/16$. With $C_3$ independent of $r$ and $\epsilon_0$ we therefore obtain
\[
|t^\beta u_{\rm d}-\mathsf cF|\le(\theta_i+C_3\,\mathsf b)\,F
\]
on $\partial\mathcal N$, and by the maximum principle in $\mathcal N$. At the points of $L_r\cap X_+$ with $|x|\le\epsilon_0r$ we have $1-2\epsilon_0^2\le|z|^2/r^2\le1$, hence $\mathsf b\le(4+M)\epsilon_0^2$. Moreover $F=\mathsf P\,(1+O(1/t))$ at these points, while where $|x|\ge\epsilon_0r$ we have $\mathsf P=1+O_{\epsilon_0}(1/t)$ and Step~1 applies. Letting first $i$ tend to infinity and then $\epsilon_0$ tend to zero we obtain \eqref{eq:coeff} along the subsequence of radii $r_i$.

\emph{Step 3: all radii.} Let $\eta>0$. Let $\mathsf B^+=V$ if $\mathsf c+\eta\ge0$ and $\mathsf B^+=v$ otherwise, $\mathsf B^-=v$ if $\mathsf c-\eta\ge0$ and $\mathsf B^-=V$ otherwise. Then $(\mathsf c+\eta)\mathsf B^+$ is superharmonic, $(\mathsf c-\eta)\mathsf B^-$ is subharmonic, and both vanish on $\{D=0\}$. By Step~2 and Proposition~\ref{prop:bar}(iii), for $i$ large,
\[
(\mathsf c-\eta)\,\mathsf B^-\le u_{\rm d}\le(\mathsf c+\eta)\,\mathsf B^+
\]
on $L_{r_i}\cap X_+$, and by Lemma~\ref{lem:conf} on $X_+\cap\Omega_{r_i}$. Again by Proposition~\ref{prop:bar}(iii), the uniform upper and lower limits of $\tau_\rho^\beta u_{\rm d}/\mathsf P$ as $\rho\to0$ lie between $\mathsf c-\eta$ and $\mathsf c+\eta$. Since $\eta$ is arbitrary, \eqref{eq:coeff} holds.

The estimate for $\mathsf c(u)$ follows from Theorem~\ref{teo:opt}(i); for the function of Theorem~\ref{teo:opt}(ii) we have $\mathsf c(u)>0$.
\end{proof}

\noindent By the Riesz theorem there is therefore a finite signed measure $\nu_R$ on $L_R$, invariant under $\mathbb G$ and antisymmetric with respect to $\sigma_{xy}$, such that $\mathsf c(h_b)=\int_{L_R}b\,\dd\nu_R$ for every $b\in C(L_R)$.

In \cite{M2} the Picard principle, the existence of the limit and the decomposition of positive functions are derived from the following condition. On $A_{\mathsf k}$, $\mathsf k\ge2$, the conclusions hold (Theorems~\ref{teo:A} and~\ref{teo:prof}), but the condition does not.

\begin{defi}[{\cite[Definition~5.13]{M2}}]\label{def:HS}
The germ $X$ satisfies condition \textup{(HS)} if there are $b\ge2$, $C\ge1$ and radii $r_j\downarrow0$, with $br_j<r_0$, such that for every $j$ and every harmonic function $v>0$ on $A(r_j/b,br_j)$
\[
\sup_{L_{r_j}}v\le C\inf_{L_{r_j}}v .
\]
\end{defi}

\begin{cor}[Condition (HS)]\label{cor:HS}
For $m\ge3$ condition \textup{(HS)} fails on $X$.
\end{cor}
\begin{proof}
Let $u$ be bounded harmonic with $\mathsf c(u)\ne0$ and let $W(r)=\osc_{\Omega_r}u=\osc_{L_r}u$. By Theorem~\ref{teo:coeff}, $W(r)$ is asymptotic to $2|\mathsf c(u)|(\log(1/r))^{-\beta}$, hence $W(r)/W(br)\to1$ for every $b\ge2$. If (HS) held with constants $b$, $C$ and radii $r_j$, the Harnack inequality on $L_{r_j}$ applied to $u-\inf_{\Omega_{br_j}}u$ and to $\sup_{\Omega_{br_j}}u-u$, which are positive except in the trivial case, would give by summation
\[
W(r_j)\le\frac{C-1}{C+1}\,W(br_j).
\]
\end{proof}

\begin{oss}[Poincar\'e constant of the annuli]\label{oss:poinc}
Let $\chi_0\in C^\infty(\R)$ be odd, nondecreasing and equal to $1$ on $[1,\infty)$. Let $f_r=\chi_0(D/L)$ with $L=(m-2)\log(1/r)/2$, extended by the values $1$ and $-1$ where $z=0$; it is smooth, being locally constant near these points. Where $3r/4<|x|<r$ and $r/4<|z|<r/2$ we have $|y|=O(r^{m-1})$ and $D=2L+O(1)$: for $r$ small this set is contained in $A(r/2,2r)$, has measure at least $cr^4$, and $f_r=1$ on it. On its symmetric image $f_r=-1$. Where $0<D<L$ we have $\delta(z)<|x|<\delta(z)e^{L/2}\leq|z|$ and $|\nabla D|\le C/|x|$, hence
\[
\int_{A(r/\mathsf Q,\mathsf Q r)}|\nabla f_r|^2\,\dd\tau\le\frac C{L^2}\int_{|z|\le\mathsf Q r}\int_{\delta(z)}^{\delta(z)e^{L/2}}\frac{\dd\mathsf s}{\mathsf s}\,\dd^2z\le\frac{C\,r^2}{\log(1/r)} .
\]
The left-hand side of the inequality in Proposition~\ref{prop:cor} is at least $cr^4$ and $\osc f_r=2$. With a function $\Lambda(r)$ in place of $\log(1/r)$ we would therefore have $c\le C\Lambda(r)/\log(1/r)+Cr^\vartheta$: the logarithmic factor cannot be replaced by a function of lower order.
\end{oss}

\subsection*{Real germs}\addcontentsline{toc}{subsection}{Real germs}
The assumptions of Section~\ref{sec:pos}, namely a subanalytic germ with an isolated singularity and connected link, suffice to describe the limit values at the vertex (Theorem~\ref{teo:cl}) and for the equivalence between the existence of the limit and the Picard principle (Corollary~\ref{cor:eq}), but not for the existence of the limit. In the proof of Theorem~\ref{teo:A} the complex structure enters twice: the minimality of $X^*$ gives the weighted energy estimate (Proposition~\ref{prop:en}), and the one-dimensional slices of linear projections, which are connected Riemann surfaces and branched coverings of a disc, give the logarithmic Poincar\'e inequality on annuli (Proposition~\ref{prop:cor}). Theorem~\ref{teo:reale} shows that without complex structure the conclusions of Theorems~\ref{I:A} and~\ref{I:B} may fail in every real dimension $d\ge3$, even with link diffeomorphic to a sphere. The germ $X_k^{(d)}$ consists of two lobes joined by a neck of radius of order $z^{k+1}$: the conductance of the neck is a power of $r$, whereas on $A_{\mathsf k}$ it is of order $1/\log(1/r)$ (Remark~\ref{oss:poinc}), and a bounded harmonic function may have different limits on the two lobes. For $d=2$ the connectedness of the link suffices \cite[Section~1.2]{M2}, \cite{M1}. The link is a closed curve and the product structure identifies $\Omega_R$ with $S^1\times(0,R)$; with the conformal structure of the induced metric, $\Omega_R$ is conformally equivalent to a circular annulus. Since the vertex has zero capacity (Lemma~\ref{lem:max}) and the energy is a conformal invariant in dimension $2$, comparison with the capacity $2\pi/\log(b/a)$ of circular annuli shows that the end corresponding to the vertex is a point, while the one corresponding to $L_R$ is not: $\Omega_R$ is conformal to a punctured disc. In dimension $2$ harmonicity depends only on the conformal structure, and every bounded harmonic function has a limit by the removable singularity theorem. The condition $d\ge3$ is therefore optimal. For $d=3$ the following result is in \cite[Theorem~9.4 and Corollary~10.5]{M3}. Let $d\ge3$ and $k\ge1$ be integers and, for $z>0$ and $|t|\le2$,
\[
\mathsf H=\tfrac12\Bigl(t^2-1+\sqrt{(t^2-1)^2+4z^{2k}}\Bigr),\qquad\mathsf B=(4-t^2)\,\mathsf H,\qquad\mathsf a=z\sqrt{\mathsf B};
\]
and, in $\R\times\R^{d-1}\times\R$ with coordinates $(x_1,y,z)$,
\[
X_k^{(d)}=\{0\}\cup\bigl\{|y|^2=z^2\,\mathsf B(x_1/z,z),\ |x_1|\le2z,\ 0<z<z_*\bigr\},
\]
with $z_*>0$ small. The function $\mathsf a$ is the angular radius of the sections $\{z=\text{const}\}$, while $r$ always denotes a value of $\rho$. For non-rational $k$ the set would not be semialgebraic.

\begin{teo}\label{teo:reale}
For every pair of integers $d\ge3$, $k\ge1$ the germ $X_k^{(d)}$ is semialgebraic, of dimension $d$, analytic away from $0$, Whitney regular at $0$ and with link diffeomorphic to $S^{d-1}$. It carries a bounded harmonic function with no limit at $0$, and for every small $R$ the cone $\mathcal K_R\cup\{0\}$ has at least two extreme rays.
\end{teo}
\begin{proof}
We follow the construction and the seven steps of the proof of \cite[Theorem~9.4]{M3}, written for $d=3$, and indicate the changes. The parametrization is $(z,t,\omega)\mapsto(zt,\mathsf a(z,t)\omega,z)$, $\omega\in S^{d-2}$. The block of the metric in the variables $(z,t)$ and its determinant $\mathfrak D=z^2+\mathsf a_t^2+(z\mathsf a_z-t\mathsf a_t)^2$ are those of \cite[Lemma~9.1]{M3}; the angular block is $\mathsf a^2g_{S^{d-2}}$ and $\dd\tau=\mathsf a^{d-2}\sqrt{\mathfrak D}\,\dd z\,\dd t\,\dd\omega$. Parts (a), (d), (e) of that lemma hold with the same proof. From $\mathsf a\sqrt{\mathfrak D}\le Cz^2$ and $\mathsf a\le Cz$ it follows that $\mathsf a^{d-2}\sqrt{\mathfrak D}\le Cz^{d-1}$, hence $\tau(\Omega_r)\le Cr^d$. We work with functions invariant under $SO(d-1)$ and odd in $t$; $u_Z$ is the limit, as $\varepsilon\to0$, of the solutions on $\{\varepsilon<z<Z\}$ with datum $\mathsf f(t)$ on both boundary cross-sections, where $\mathsf f$ is smooth, odd, nondecreasing and equal to $1$ for $t\ge1/2$. We have $0\le u_Z\le1$ for $t\ge0$. Fluxes through the sections and the links are taken in the direction of increasing $z$ and $\rho$; through $\{t=0\}$ we take the opposite of the flux leaving $\{t>0\}$. Estimates at scale $s$ are understood for $s<Z/8$. For fixed $z$ the map $y\mapsto y/(z\sqrt{\mathsf H})$ identifies the section with a sphere, and near $t=\pm2$ we have $\mathsf B_t\neq0$ and $t$ is a smooth function of $z$ and $|y|^2$.

\emph{Step 1.} In the neck $\{|t|\le1/2\}$, $\mathsf a$ is comparable to $z^{k+1}$, and the energy of $u_Z$ is at most $CZ^{(k+1)(d-2)}$. The junction term near the vertex is $O(\varepsilon^{d-2})$.

\emph{Step 2.} The rescaled Dirichlet form has weight $(\mathsf a/s^{k+1})^{d-2}$, which converges with all derivatives to a positive function; $|\partial_tu_Z(z,0)|\le C$ for $z<Z/2$.

\emph{Step 3.} The flux through $\{t=0\}$ per unit height is at most $C\mathsf a(z,0)^{d-2}z^{-1}\le Cz^{(k+1)(d-2)-1}$. The factor in the Cauchy--Schwarz inequality for the flux through the sections is at most $Cs^{d-1}$, and $\int_0s^{1-d}\dd s=\infty$: this flux tends to zero at the vertex. The flux through $L_r\cap\{t>0\}$ therefore lies between $0$ and $Cr^{(k+1)(d-2)}$.

\emph{Step 4.} We write $\dd\tau=r^{d-1}\mathsf j\,\dd r\,\dd t\,\dd\omega$, with $r=\rho$; since $\dd z=\dd r/\partial_z\rho$ at fixed $t$, we have $\mathsf j=\mathsf a^{d-3}\,(\mathsf a\sqrt{\mathfrak D})/(r^{d-1}\partial_z\rho)$, with $\mathsf a^{d-3}=z^{d-3}(4-t^2)^{(d-3)/2}\mathsf H^{(d-3)/2}$, and $0\le\mathsf j\le C$, $\mathsf j\to0$ for $0<t<1$ and $\mathsf j\to\mathsf j_0>0$ for $1<t<2$. Let $\bar u$ be the mean of $u_Z$ on $L_r\cap\{t>0\}$ with density $\mathsf j$. In the equation for $\bar u'$ the flux term is $O(r^{k(d-2)-1})$. The difference between the radial field of the parametrization and $\nabla\rho$ is $O(r^{k/2})$, and the corresponding term contributes on $(s,2s)$ at most
\[
C\,(s^{d-2})^{1/2}\Bigl(\int_s^{2s}r^{k-d+1}\,\dd r\Bigr)^{1/2}\le C\,s^{k/2},
\]
by the Caccioppoli estimate. At the poles $t=\pm2$, for $r$ in a compact interval of $(0,Z)$, the factor $\mathsf a^{d-3}$ has derivatives in $r$ dominated by $C(4-t^2)^{(d-3)/2}$, while $\mathsf a\sqrt{\mathfrak D}$ is the square root of a smooth positive function, because $\mathsf a\mathsf a_t=z^2\mathsf B_t/2\neq0$; differentiation of the mean under the integral sign is therefore legitimate.

\emph{Step 5.} The density $\mathsf j$ is semialgebraic and bounded, and the estimate of its total variation is unchanged. Hence $\bar u$ has a limit $\bar u(0)$, with an error uniform in $Z$.

\emph{Step 6.} The rescaled energy $Z^{2-d}\int|\nabla u_Z|^2\dd\tau$ is at most $CZ^{k(d-2)}$, hence $1-u_Z=O(Z^{k(d-2)/2})$ on interior compact subsets of the rescaled lobe $\{t>1\}$, and $\bar u(0)\to1$ as $Z\to0$. We fix $Z$ with $\mathsf c:=\bar u(0)>0$.

\emph{Step 7.} The rescaled limit of the lobe is a cone over a smooth link diffeomorphic to $S^{d-1}$, with a half-line of codimension $d-1\ge2$ removed. This half-line has zero local capacity: for $d\ge4$ a linear cutoff suffices, with energy $O(\delta^{d-3})$ in a tube of radius $\delta$; for $d=3$ we use the logarithmic cutoff between the distances $\delta^2$ and $\delta$, with energy $O(1/\log(1/\delta))$, as in \cite[Theorem~9.4, Step~7]{M3}. The rescaled limits then extend weakly across the half-line, as in Step~1 of the proof of Theorem~\ref{teo:coeff}. Bounded harmonic functions on the whole cone are constant, because the coefficients with respect to the eigenfunctions of the link solve $b''+(d-1)r^{-1}b'-\lambda r^{-2}b=0$. The constant is identified through $\bar u$: in the neck $\mathsf j\to0$, the strip $\{1<t<1+\eta\}$ has mass $O(\eta)$ uniformly, and on the rest of the lobe the convergence is uniform on compact sets, poles included; by dominated convergence the constant is $\bar u(0)=\mathsf c$. It follows that $u_Z\to\mathsf c$ along $\{t\ge t_1\}$ for every $t_1>1$ and, by oddness, $u_Z\to-\mathsf c$ along $\{t\le-t_1\}$.

The function $u_Z$ has no limit at $0$. By Corollary~\ref{cor:eq} the Picard principle fails. Since $d\ge3$, the link is connected and $\tau(\Omega_r)\le Cr^d$, the assumptions of \cite[Section~10]{M3} hold, and $u_Z$ satisfies those of \cite[Theorem~10.3]{M3}; we apply \cite[Theorem~10.4]{M3}, which gives at least two extreme rays of $\mathcal K_R\cup\{0\}$.
\end{proof}

\noindent For $d=4,6,\dots$ the germs $X_k^{(d)}$ have the same real dimension and the same topological type of the link as a regular point of a complex manifold. The contrast with Theorem~\ref{teo:A} lies in the conductance of the neck: for $X_k^{(d)}$ it is a power of $r$, summable over dyadic scales; for $A_{\mathsf k}$, $\mathsf k\ge2$, it is of order $1/\log(1/r)$, which is not summable.

\section*{Acknowledgements}
The author thanks Prof.~Fulvio Lazzeri for interesting discussions and the speakers of the conference \emph{Perspectives in complex differential geometry} (University of Parma, 17--18 December 2026) for the insights arising from the conference.

This work made use of the assistance of the artificial intelligence models Claude Opus 5.5 and GPT-6.2, employed interactively during the research. The author takes full responsibility for the content of the paper.

\end{document}